\documentclass[a4paper,11pt,twoside]{article}
\usepackage{amsmath,amssymb,amsthm}
\usepackage{indentfirst}
\usepackage[numbers,sort&compress]{natbib}
\usepackage[colorlinks,citecolor=blue,linkcolor=blue,urlcolor=blue]{hyperref}
\usepackage{setspace}
\hypersetup{pdftitle={The Szego-Weinberger inequality on the sphere under a volume constraint}}
\newtheorem{theorem}{Theorem}[section]
\newtheorem{Lemma}{Lemma}[section]
\newtheorem{proposition}{Proposition}[section]
\theoremstyle{remark}
\newtheorem{remark}{Remark}[section]
\numberwithin{equation}{section}
\allowdisplaybreaks[2]

\newcommand{\Sn}{\mathbb S^n}
\newcommand{\Rn}{\mathbb R^{n+1}}
\newcommand{\ds}{\,d\sigma}
\newcommand{\A}{\mathcal A}
\newcommand{\Q}{\mathcal Q}
\newcommand{\sym}{\mathbin{\triangle}}
\newcommand{\Om}{\Omega}
\newcommand{\ga}{\gamma_n}
\newcommand{\norm}[1]{\left\|#1\right\|_{L_2(\Sn)}}
\date{}
\begin{document}
\markboth{The half-volume spherical Szegő–Weinberger inequality}{The half-volume spherical Szegő–Weinberger inequality}
\baselineskip 0.22in
\title{\bfseries The Szeg\H{o}--Weinberger inequality on the sphere under a half-volume constraint}
% Author names and affiliations may be inserted here.
\author{
Weiping Yan,\footnote{E-mail:\, {\tt yanwp@gxu.edu.cn (W. Yan)}, {\tt 2506401006@st.gxu.edu.cn (S. Li)}, Corresponding author: Weiping Yan.}
\thanks{School of Mathematics, Center for Applied Mathematics of Guangxi (Guangxi University),Guangxi University, Nanning 530004, P.R. China.}
\quad\quad
Shilong Li
\thanks{School of Mathematics, Guangxi University, Nanning 530004, P.R. China.}
}

\maketitle
\vspace{-2.4em}
\begin{abstract}
We study the maximization of the first nonzero Neumann eigenvalue of
the Laplace--Beltrami operator on the unit sphere $\Sn$ with $n\geq 2$.
We show that, among all Lipschitz domains of prescribed volume not
exceeding that of a hemisphere, the geodesic ball is the unique maximizer
up to rotations. Moreover, we obtain a quantitative stability result in
terms of the Fraenkel asymmetry of the domain.


\end{abstract}
\baselineskip 0.25in

\section{Introduction}\label{sect:1}

Let $\Om$ be a connected Lipschitz domain in the unit sphere
$\Sn\subset\Rn$ for $n\geq 2$. In this paper, we consider the Neumann
eigenvalue problem
\begin{equation*}\tag{N}\label{N}
 \left\{\begin{aligned}
 -\Delta_{\Sn}u&=\mu u &&\text{in } \Om,\\
 \frac{\partial u}{\partial\nu}&=0 &&\text{on } \partial\Om,
 \end{aligned}\right.
\end{equation*}
where $\nu$ denotes the outward unit normal to $\partial\Om$ in $\Sn$.
It is well known that the eigenvalues of \eqref{N}, counted with
multiplicity, can be arranged as
$$
 0=\mu_0(\Om)<\mu_1(\Om)\leq\mu_2(\Om)\leq\cdots\longrightarrow+\infty.
$$
In particular, the first nonzero eigenvalue is characterized by
\begin{equation}\label{Rayleigh}
 \mu_1(\Om)=\min_{\substack{u\in H^1(\Om)\setminus\{0\}\\
                  \int_\Om u\ds=0}}
 \frac{\displaystyle\int_\Om|\nabla u|^2\ds}
      {\displaystyle\int_\Om u^2\ds}.
\end{equation}
Here and throughout this paper, $|E|$ denotes the volume of a measurable
set $E\subset\Sn$ and $\sigma(E)={|E|\over|\Sn|}$. For convenience, we write $\nabla$ and
$\Delta$ for the gradient and the Laplace-Beltrami operator on $\Sn$,
respectively. If $\Om$ has more than one connected component, then
$\mu_1(\Om)=0$ under the above numbering.

The classical Szeg\H{o}-Weinberger inequality asserts that
among bounded domains of prescribed volume in $\mathbb{R}^n$, the
first positive Neumann eigenvalue is maximized by a ball.
In 1954, Szeg\H{o} \cite{Szego} first proved that the disk maximizes the first
nonzero Neumann eigenvalue among all bounded simply connected planar
domains of prescribed area. Weinberger \cite{Weinberger} extended this
result to arbitrary bounded domains in $\mathbb R^n$ without any topological
restrictions. His proof relies on the construction of test functions
by extending the first nonconstant Neumann eigenfunctions of the ball
to the whole space $\mathbb R^n$. As observed by Chavel
\cite[p.~94]{Chavel}, Weinberger's method also applies to hyperbolic
space $\mathbb H^n$, where geodesic balls maximize $\mu_1$ among all
bounded domains of prescribed volume (see \cite[Section~6]{AB}).

On the sphere, the corresponding problem is considerably more
delicate. Bandle \cite{Bandle} established the inequality for
simply connected domains in $\mathbb S^2$ of area at most
$2\pi$. Ashbaugh \& Benguria \cite{AB} established the
Szeg\H{o}--Weinberger inequality under the assumption that $\Om$ is
contained in a hemisphere. For $0<|\Om|<{|\Sn|\over2}$,  Bucur \& Martinet \& Nahon
\cite{BMN} constructed a density $0\leq\rho\leq1$ on $\mathbb S^2$
of mass less than $2\pi$ whose numerically computed first nonzero
eigenvalue exceeds that of the geodesic ball of the same mass. For simply
connected domains in $\mathbb S^2$, Provenzano \& Savo \cite{PS}
established the Szeg\H{o}--Weinberger inequality for the full range
of areas. Recently, Bucur \& Laugesen \& Martinet \& Nahon \cite{BLMN}
constructed counterexamples for multiply connected domains of
sufficiently large area in $\mathbb S^2$.
Higher-dimensional
counterexamples were subsequently obtained by Hu \& Liu \& Wu \& Zou \cite{HLWZ}, even among smooth simply connected
domains.
The question of whether the inequality holds under the sole
volume restriction $|\Om|\leq{|\Sn|\over2}$, without any additional
geometric or topological assumptions, was explicitly raised
in \cite{BLMN}. It is also related to the half-volume
version of Conjecture~1.3 in \cite{LL}. The main purpose of
this paper is to answer this question and to establish a
quantitative stability estimate.

Let $B_R(a)$ be the geodesic ball (spherical cap) of radius $R$
centered at $a\in\Sn$.
When the choice of the center is immaterial, we simply write $B_R$.
$R$ is determined by $|B_R|=|\Om|$. 
%We are concerned with the Szeg\H{o}--Weinberger inequality on the sphere
%\begin{equation}\label{SW}
 %\mu_1(\Om)\leq\mu_1(B_R).
 %\end{equation}

\begin{theorem}\label{T1}
 Let $\Om\subset \Sn$ be a connected Lipschitz domain with $0<|\Om|\leq{|\Sn|\over 2}$ and $n\geq2$. 
Then 
$$
 \mu_1(\Om)\leq\mu_1(B_R)~~\text{for}~~ |B_R|=|\Om|, 
  $$
where equality holds if and only if $\Om$ is a geodesic ball.
\end{theorem}

The main difficulty of above result is to remove the topological restriction of domain.
The original ideas of proof is to introduce a Poisson correction to
adapt the test functions in \eqref{Rayleigh} to the geometry of
$\partial\Om$. The first nonconstant Neumann eigenfunctions of $B_R(a)$
can be extended to Lipschitz functions on the whole sphere. Indeed, for any bounded radial function \(g(\theta)\), there is
$$
|g(\theta)(x-a\cos\theta)|=|g(\theta)|\sin\theta\leq\|g\|_{L^\infty}\sin\theta
\xrightarrow{\theta\to\pi^-}0
$$
which means \(x\to-a\), and it may belong to $\Om$. 
We define
\begin{equation*}
 X(x)=
 \begin{cases}
  0,&\theta=0,\\[3pt]
  \displaystyle\frac{J(\theta)}{\sin\theta}
  (x-a\cos\theta),&0<\theta<R,\\[7pt]
  x-a\cos R,&R\leq\theta\leq\pi,
 \end{cases}
\end{equation*}
where $\theta=d(a,x)$ and $J$ is the radial factor of the
first nonconstant Neumann eigenfunctions of $B_R(a)$,
normalized by $J(R)=\sin R$. This construction indeed avoids the common zero at the antipodal point due to
$X(-a)=-a-a\cos R=-(1+\cos R)a\neq0$.
We notice that the differential of $X$ agrees with that of $x$
outside $B_R(a)$. Thus the mixed term involving the differentials of
$X$ and $\nabla\psi$ in the Dirichlet integral gives rise to
$\Delta\psi$. It leads us to consider
\begin{equation}\label{Poisson}
 \Delta\psi=\chi_\Om-\chi_{B_R(a)}\quad\text{in }\Sn,\qquad
 \int_{\Sn}\psi\ds=0,
\end{equation}
where $\chi_E$ denotes the characteristic function of $E$.
More precisely, we take as test functions the components of
\begin{equation}\label{test}
 F+sx,\qquad F=X-Y,\qquad
 Y=\nabla\psi+\frac13\psi x,\qquad s\geq0.
\end{equation}
Since $|\chi_\Om-\chi_{B_R(a)}|^2
=\chi_{\Om\sym B_R(a)}$, it holds
$$
 \int_{\Sn}|\Delta\psi|^2\ds
 =\int_{\Sn}|\chi_\Om-\chi_{B_R(a)}|^2\ds
 =\sigma(\Om\sym B_R(a)).
$$
This identity plays a crucial role in the cancellation of
terms in the Dirichlet integral when passing from $B_R(a)$
to $\Om$.
The choice of the coefficient $1/3$ in \eqref{test} will be
explained in Remark~\ref{choice}. By means of the Green function
of $-\Delta$ and the spherical rearrangement inequality, we
derive an estimate which allows us to choose $a$ and $s$ so
that each component of $F+sx$ has mean zero on $\Om$.

A natural question arising from Theorem~\ref{T1} concerns the
quantitative stability of the half-volume spherical Szegő–Weinberger inequality. More precisely, if the first positive Neumann
eigenvalue of $\Om$ is close to that of a geodesic ball of the
same volume, how close is $\Om$ to a geodesic ball?

In the Euclidean setting, Brasco and Pratelli \cite{BP}
established a sharp quantitative form of the
Szeg\H{o}--Weinberger inequality, i.e.,
$$
\mu_1(B)-\mu_1(\Om)\geq c_n\mu_1(B)\A(\Om)^2,
$$
where $B\subset\mathbb{R}^n$ is a ball of the same volume as $\Om$,
$\A(\Om)$ denotes the Fraenkel asymmetry of $\Om$ on $\Sn$. It is defined by
$$
 \A(\Om)=\min_{a\in\Sn}\frac{|\Om\sym B_R(a)|}{|\Om|}~~\text{for}~~|B_R|=|\Om|,
$$
where $\Om\sym B_R(a)$ denotes the symmetric difference of
$\Om$ and $B_R(a)$, i.e.,
$$
 \Om\sym B_R(a)=(\Om\setminus B_R(a))\cup(B_R(a)\setminus\Om).
$$
Since $\Sn$ is compact and the map
$a\mapsto|\Om\sym B_R(a)|$ is continuous, the minimum can be attained.
They also showed that the exponent $2$ is optimal. We refer to Brasco \& De Philippis \cite{BP0} for a survey of quantitative spectral
inequalities.
In contrast to the Euclidean case, the absence of dilation
invariance on $\Sn$ makes the dependence of the stability
estimate on the volume of $\Om$ particularly relevant.
An additional difficulty arises as the volume of $\Om$
approaches that of a hemisphere. Indeed, the coefficient
$\cos R$ in the quadratic term of our estimate tends to zero
as $R\to{\pi\over 2}$. By retaining a further remainder term in the
estimate of the Dirichlet integral of our test functions,
we obtain a quantitative stability estimate which remains
valid at the hemispherical volume.

Our second main result is the following.

\begin{theorem}\label{T2}
Let $m_0\in(0,{1\over2})$.
 Under the assumptions of Theorem~\ref{T1}, there exists a positive constant $C_{n,m_0}$ depending on $n$ and $m_0$ such that
 \begin{equation}\label{stab}
   \mu_1(B_R)-\mu_1(\Om)
   \geq C_{n,m_0}\big(\cos R\,\A(\Om)^2+\A(\Om)^3\big)
 \end{equation}
 whenever $m_0\leq\sigma(\Om)\leq{1\over2}$.
\end{theorem}

\begin{remark}
In particular, if the volume of $\Om$ is bounded away from
both zero and the volume of a hemisphere, Theorem~\ref{T2}
gives a quadratic estimate in terms of the Fraenkel asymmetry,
as in the Euclidean case. At the hemispherical volume,
\eqref{stab} reduces to
$$
 n-\mu_1(\Om)\geq C_n\A(\Om)^3,
 \qquad |\Om|=\frac{|\Sn|}{2}.
$$
It remains an interesting question whether the exponent $3$
in the last inequality can be replaced by $2$.
In fact, \eqref{stab} gives a quadratic lower
 bound in terms of $\A(\Om)$ for each fixed $R<\pi/2$. 
 For $R=\pi/2$, the first term on the
 right-hand side vanishes, but the cubic term still gives a positive
 lower bound unless $\Om$ is a hemisphere.
\end{remark}

The paper is structured as follows. In the next section we
give some estimates for the first eigenfunctions of a geodesic
ball. Section~\ref{sect:3} concerns with the solution of \eqref{Poisson}
and the integral inequality associated with $Y$. In
Section~\ref{sect:4}, the proof of Theorem~\ref{T1} is given. In the last section, we prove Theorem~\ref{T2}.
For completeness, we show the spherical rearrangement inequality
used in Section~\ref{sect:3} in the Appendix.

\section{Preliminaries}\label{sect:2}

Let $d$ denote the geodesic distance on $\Sn$. Fix $a\in\Sn$
and introduce geodesic polar coordinates about $a$. For
$x\in\Sn\setminus\{a,-a\}$, set
\[
 \theta=\theta(x)=d(a,x),\qquad
 x=a\cos\theta+\omega\sin\theta,\qquad
 \omega\in\mathbb S^{n-1}\subset a^\perp.
\]
Thus $a\cdot x=\cos\theta$. We denote 
\[
 B=B_R(a)=\{x\in\Sn:\theta<R\},\qquad
 m=\sigma(\Om)=\sigma(B),\qquad \mu=\mu_1(B_R),
\]
where $\sigma$ denotes the normalized surface measure on $\Sn$.
In particular, $0<R\leq{\pi\over2}$ and $0<m\leq{1\over2}$. Unless otherwise specified, all integrals over $\Sn$ are taken with
respect to the surface measure $d\sigma$. For a radial function $v=v(\theta)$, there are
\begin{equation}\label{radialformulas}
 \begin{aligned}
 \int_{\Sn}v(\theta)\ds
    &=\ga\int_0^\pi v(\theta)\sin^{n-1}\theta\,d\theta,
    \qquad \ga=\frac{|\mathbb S^{n-1}|}{|\Sn|},\\
 \Delta v&=v''+(n-1)\cot\theta\,v'
    =\frac{(\sin^{n-1}\theta\,v')'}{\sin^{n-1}\theta},
    \qquad 0<\theta<\pi,
 \end{aligned}
\end{equation}
and the identities
\[
 \nabla\cos\theta=a-x\cos\theta,\qquad
 a\cdot\nabla v=-\sin\theta\,v'(\theta).
\]

We recall the form of the first nonconstant Neumann eigenfunctions
of $B$ (see, e.g., \cite{AB,BMN}) and derive the radial estimates
needed below.

\begin{Lemma}\label{radial}
 Let $\{e_1,\ldots,e_n\}$ be an orthonormal basis of $a^\perp$.
 The eigenspace corresponding to $\mu$ is spanned by
$J(\theta)\,(\omega\cdot e_i)$ $(i=1,\ldots,n),$
where $J$ is normalized by $J(R)=\sin R$ and satisfies
 \begin{equation}\label{polar}
 \left\{\begin{aligned}
 &\frac{1}{\sin^{n-1}\theta}\frac{d}{d\theta}
     \left(\sin^{n-1}\theta\,\frac{dJ}{d\theta}\right)
   +\left(\mu-\frac{n-1}{\sin^2\theta}\right)J=0,
       \quad 0<\theta<R,\\
 &J(0)=0,\qquad J'(R)=0 .
 \end{aligned}\right.
 \end{equation}
 Then $\mu\geq n$ with equality precisely for $R={\pi\over2}$.
Moreover, $J'>0$ on $(0,R)$ and
 \begin{equation}\label{Jbounds}
  \sin\theta\leq J(\theta)\leq\sin R,\qquad
  0\leq J(\theta)\cot\theta-J'(\theta)\leq\cos R,
  \qquad 0<\theta\leq R .
 \end{equation}
\end{Lemma}

\begin{proof}
Recall that the Rayleigh quotient for a spherical harmonic of degree $l$
 with radial part $v$ is
$$
 \mathcal R_l(v):=\frac{\displaystyle\int_0^R
 \left(|v'|^2+\frac{l(l+n-2)}{\sin^2\theta}|v|^2\right)
                  \sin^{n-1}\theta\,d\theta}
      {\displaystyle\int_0^R |v|^2\sin^{n-1}\theta\,d\theta}.
 $$
We notice that the mean-zero condition is automatically satisfied for $l\geq1$.
Direct computations give
$$
 \mathcal R_l(v)-\mathcal R_1(v)
 =(l-1)(l+n-1)
 \frac{\displaystyle\int_0^R |v|^2\sin^{n-3}\theta\,d\theta}
      {\displaystyle\int_0^R |v|^2\sin^{n-1}\theta\,d\theta}>0,\quad \text{for}~l\geq2.
 $$
Thus it suffices to compare the cases $l=0$ and $l=1$.

 Let $v$ be the first nonconstant radial Neumann eigenfunction
 corresponding to the eigenvalue $\eta$. Differentiating
$$
 v''+(n-1)\cot\theta\,v'+\eta v=0,
 $$
 we find that $v'$ satisfies the equation corresponding to $l=1$.  By the smoothness of the radial eigenfunction at $a$, we have
$v'(\theta)=O(\theta)$ as $\theta\to0$. Thus $v'$ is admissible
for the Rayleigh quotient corresponding to $l=1$. Since
$v'(0)=v'(R)=0$, we integrate it by parts to give
$\mathcal R_1(v')=\eta$. If $v'$ were a minimizer,
 it would also satisfy $v''(R)=0$. The uniqueness of the solution of
 the equation for $v'$ would imply $v'\equiv0$, but which is a contradiction.
 Thus $\mu$ is attained for $l=1$.

Let $J$ be a minimizer of the Rayleigh quotient
\begin{equation}\label{radial-Rayleigh}
\mu=\inf_{J\not\equiv0,\,J(0)=0}
\frac{\displaystyle\int_0^R
\left(J'^2+\frac{n-1}{\sin^2\theta}J^2\right)
\sin^{n-1}\theta\,d\theta}
{\displaystyle\int_0^R J^2\sin^{n-1}\theta\,d\theta},
\end{equation}
where the infimum is taken over admissible functions of finite energy.
Taking the first variation of \eqref{radial-Rayleigh}, we obtain the Euler-Lagrange equation
\begin{equation}\label{Euler-Lagrange}
\int_0^R\left(J'\varphi'
+\frac{n-1}{\sin^2\theta}J\varphi\right)
\sin^{n-1}\theta\,d\theta
=\mu\int_0^R J\varphi\sin^{n-1}\theta\,d\theta
\end{equation}
for any $\varphi\in C^\infty([0,R])$ with $\varphi(0)=0$.
Integrating by parts in \eqref{Euler-Lagrange} yields
$$
\int_0^R\left\{
-\frac{d}{d\theta}\left(\sin^{n-1}\theta\,J'\right)
+(n-1)\sin^{n-3}\theta\,J
-\mu\sin^{n-1}\theta\,J
\right\}\varphi\,d\theta+\sin^{n-1}R\,J'(R)\varphi(R)=0.
$$

Note that $\varphi(R)$ being arbitrary and $\sin R>0$. 
The natural boundary condition $J'(R)=0$.
Thus equation (\ref{Euler-Lagrange}) with the regularity condition at $\theta=0$ gives (\ref{polar}).
Furthermore, by use of elliptic regularity, $J(\theta)(\omega\cdot e_1)$ is smooth
in $B$. So restricting it to the geodesic
$s\mapsto a\cos s+e_1\sin s$ gives a smooth odd extension of $J$
across $0$. If $J$ vanished in $(0,R]$, then $J'\equiv0$, it contradicts with the uniqueness of the differential equation. 
Thus it should be $J>0$ on $(0,R]$, and we can normalize
 it by $J(R)=\sin R$. Uniqueness for the data at $R$ shows that
 the radial factor is unique up to scale. The degree-one spherical
 harmonics are spanned by $\omega\cdot e_i$, as asserted.

 By \eqref{polar}, it holds
 $$
 \big(\sin^{n-1}\theta\,J'\big)'=\left(\frac{n-1}{\sin^2\theta}-\mu\right)\sin^{n-1}\theta\,J .
 $$
 The factor in parentheses is strictly decreasing on $(0,R)$.
 Since $\sin^{n-1}\theta\,J'$ vanishes at both endpoints, its
 derivative changes sign exactly once, from positive to negative.
 Hence $J'>0$ on $(0,R)$ and $J(\theta)\leq J(R)=\sin R$.

 The function $\sin\theta$ solves the differential equation in
 \eqref{polar} with $\mu$ replaced by $n$. We set
 $$
 P(\theta)=J(\theta)\cot\theta-J'(\theta).
 $$
 It follows from the continuity of $J(\theta)=J'(0)\theta+O(\theta^3)$ that $P(0)=0$. At the other endpoint, $P(R)=\sin R\cot R=\cos R$.
 By \eqref{polar}, it holds
 \begin{equation}\label{Peq}
    P'+n\cot\theta\,P=(\mu-n)J .
 \end{equation}
 Multiplying it by $\sin^n\theta$ and integrating to get
 $$
 \sin^n\theta\,P(\theta)=(\mu-n)\int_0^\theta J(s)\sin^n s\,ds,
 $$
 which means
 $$
 \mu-n={\sin^n R\cos R\over \int_0^R J(s)\sin^n s\,ds}\geq0.
 $$ 
 The same identity gives $P\geq0$. Due to
$$
 \left(\frac{J}{\sin\theta}\right)'=-\frac{P}{\sin\theta}\leq0
 \qquad\text{and}\qquad \frac{J(R)}{\sin R}=1,
 $$
it holds that $J(\theta)\geq\sin\theta$.

 Moreover, if $P>\cos R$, it takes a positive maximum
 at some $\theta_0\in(0,R)$, which means $P'(\theta_0)=0$. We differentiate \eqref{Peq} to derive
 $$
 P''(\theta_0)=(\mu-n)J'(\theta_0)+\frac{nP(\theta_0)}{\sin^2\theta_0}>0,
 $$
which gives a contradiction. This completes \eqref{Jbounds}.
\end{proof}

We now derive an upper bound for $\mu$. Since
$$
P_{a^\perp}x=\omega\sin\theta,\quad d\sigma(x)=\frac{1}{|\mathbb S^n|}
\sin^{n-1}\theta\,d\theta\,dS(\omega).
$$
Here \(dS(\omega)\) denotes the standard surface measure on \(\mathbb S^{n-1}\), it holds
$$
\begin{aligned}
\int_B(x-a\cos\theta)\,d\sigma(x)
&=\frac1{|\mathbb S^n|}
\int_0^R\int_{\mathbb S^{n-1}}
\omega\sin^n\theta\,dS(\omega)\,d\theta\\
&=\frac1{|\mathbb S^n|}
\int_0^R\sin^n\theta\,d\theta
\int_{\mathbb S^{n-1}}\omega\,dS(\omega)\\
&=0,
\end{aligned}
$$
where the last step is due to
$$
\int_{\mathbb S^{n-1}}\omega\,dS(\omega)
=-\int_{\mathbb S^{n-1}}\omega\,dS(\omega)=0.
$$

Denote $Z:=x-a\cos\theta=(Z_1,\ldots,Z_{n+1})$. There is $\int_B Z_i\,d\sigma=0$.
We notice that the Rayleigh variational principle gives
\begin{equation}\label{Yan0-2}
\mu\int_B Z_i^2\,d\sigma
\leq\int_B|\nabla Z_i|^2\,d\sigma,
\qquad i=1,\ldots,n+1,
\end{equation}
and it follows from the geodesic
polar coordinates that
\begin{equation}\label{Yan0-3}
|x-a\cos\theta|^2=\sin^2\theta,\quad
 |\nabla(x-a\cos\theta)|^2=\cos^2\theta+(n-1)=n-\sin^2\theta,
\end{equation}
thus summing (\ref{Yan0-2}) over \(i\), upon (\ref{Yan0-3}), we derive
$$
\begin{aligned}
\mu\int_B\sin^2\theta\,d\sigma
&=\mu\int_B|Z|^2\,d\sigma\leq\int_B|\nabla Z|^2\,d\sigma\\
&=\int_B(n-\sin^2\theta)\,d\sigma\\
&=nm-\int_B\sin^2\theta\,d\sigma,
\end{aligned}
$$
which gives
$$
 \mu\leq
 \frac{nm-\int_B\sin^2\theta\ds}{\int_B\sin^2\theta\ds}.
$$

Note that
$$
 (\sin^n\theta\cos\theta)'
 =n\sin^{n-1}\theta-(n+1)\sin^{n+1}\theta.
$$
By use of \eqref{radialformulas}, we integrate it over $(0,R)$ to derive
\begin{align*}
 nm-(n+1)\int_B\sin^2\theta\ds
 &=\ga\sin^n R\cos R\\
 &=n\ga\cos R\int_0^R\cos\theta\sin^{n-1}\theta\,d\theta\\
 &=n\cos R\int_B\cos\theta\ds .
\end{align*}

Since $n\geq2$, it holds
\[
 n-\sin^2\theta-n\cos\theta
 =(1-\cos\theta)(n-1-\cos\theta)\geq0.
\]
Together with Lemma~\ref{radial}, this gives
\begin{equation}\label{rough}
 0\leq1-\frac n\mu
 \leq\frac{n\cos R\int_B\cos\theta\ds}
 {nm-\int_B\sin^2\theta\ds}
 \leq\cos R .
\end{equation}

We now define the extension mentioned in section 1 by
\begin{equation}\label{X}
 X(x)=\begin{cases}
     0,&\theta=0,\\
     J(\theta)\omega,&0<\theta<R,\\
     x-a\cos R,&R\leq\theta\leq\pi,
 \end{cases}
 \qquad W(x)=X(x)-(x-a\cos R).
\end{equation}
The normalization $J(R)=\sin R$ gives
$J(R)\omega=x-a\cos R$ on $\partial B$. Thus
$X\in W^{1,\infty}(\Sn;\mathbb R^{n+1})$ and
$W=0$ on $\Sn\setminus B$. In particular,
$W|_B\in H_0^1(B;\mathbb R^{n+1})$.

For vector-valued functions $U,V$, we define
\begin{equation}\label{quadratic}
 \begin{aligned}
 q(U,V)&:=\sum_{i=1}^{n+1}\nabla U_i\cdot\nabla V_i
             -\mu U\cdot V,
 & q(U)&=q(U,U),\\
 \Q_E(U,V)&:=\int_E q(U,V)\ds,
 & \Q_E(U)&=\Q_E(U,U).
 \end{aligned}
\end{equation}
In particular, by Lemma~\ref{radial} and the Neumann boundary
condition, we have
\begin{equation}\label{weak}
  \Q_B(X,V)=0,\qquad
  V\in H^1(B;\mathbb R^{n+1}).
\end{equation}

\begin{Lemma}\label{error}
 For $x\in B$, we have
 \begin{align}
 q(x-a\cos R)-q(X)+|\nabla W|^2-2&\leq-(2\mu-n+2)|W|^2,\label{error1}\\
 q(W,x)+1&\geq0.\label{error2}
 \end{align}
\end{Lemma}
\begin{proof}
 Set $L=1+\sum_{i=1}^{n+1}\nabla x_i\cdot\nabla W_i-\mu X\cdot W$.
 Since $a\cdot W=\cos R-\cos\theta$ in $B$, a direct calculation gives
 \begin{eqnarray*}
 &&q(x-a\cos R)-q(X)+|\nabla W|^2-2=-2L-\mu|W|^2,\\
 &&q(W,x)+1=L+\mu\big(|W|^2+\cos R(\cos\theta-\cos R)\big).
 \end{eqnarray*}
 Consequently, it suffices to show that
 \begin{equation}\label{L}
   2L\geq(\mu-n+2)|W|^2.
 \end{equation}

 For $0<\theta<R$, it has
 $$
   X=J(\theta)\omega,\qquad
   W=(J(\theta)-\sin\theta)\omega-(\cos\theta-\cos R)a .
 $$
 In the radial direction,
 $\partial_\theta x\cdot\partial_\theta X=\cos\theta\,J'$.
 Each of the $n-1$ orthonormal angular directions contributes
 ${J\over\sin\theta}$ to $\sum_i\nabla x_i\cdot\nabla X_i$. Thus we have
 $$
 L=(n-1)\left(\frac{J}{\sin\theta}-1\right)+\cos\theta\,J'-\mu J(J-\sin\theta).
 $$
 In particular, $L(R)=0$. We differentiate it with respect to $\theta$
 and using \eqref{polar} to find
 \begin{eqnarray*}
  &&\frac{d}{d\theta}\left((n-1)\frac{J}{\sin\theta}+\cos\theta\,J'\right)=(n-2)\sin\theta\,J'-\mu J\cos\theta,\\
  &&\frac{d}{d\theta}\big(-\mu J(J-\sin\theta)\big)
 =-2\mu JJ'+\mu\sin\theta\,J'+\mu J\cos\theta,
  \end{eqnarray*}
 summing up above two equalities, by Lemma~\ref{radial}, we obtain
\begin{eqnarray}\label{Yan0-4}
 -L'&=&2\mu JJ'-(\mu+n-2)\sin\theta\,J'\nonumber\\
 &=&\big((\mu-n+2)\sin\theta
       +2\mu(J-\sin\theta)\big)J'\nonumber\\
 &\geq&(\mu-n+2)\sin\theta\,J'.
\end{eqnarray} 
 
 On the other hand, note that $|W|^2=(J-\sin\theta)^2+(\cos\theta-\cos R)^2$.
 Recalling $P=J\cot\theta-J'$ and using \eqref{Jbounds}, it holds
 \begin{eqnarray}\label{Yan0-5}
    -\frac12\frac{d}{d\theta}|W|^2
      &=&-(J-\sin\theta)J'+J\cos\theta-\cos R\sin\theta\nonumber\\
      &=&\sin\theta\,J'-(J-\sin\theta)J'-(\cos R-P)\sin\theta\nonumber\\
      &\leq&\sin\theta\,J'.
 \end{eqnarray}
 Since $\mu-n+2>0$ and $L$ and $W$ vanish at $\theta=R$,
 integration (\ref{Yan0-4}) and (\ref{Yan0-5}) from $\theta$ to $R$ respectively, we derive
 $$
 L(\theta)\geq(\mu-n+2)\int_\theta^R\sin s\,J'(s)\,ds\geq\frac{\mu-n+2}{2}|W|^2 .
 $$
 This proves \eqref{L} for $0<\theta<R$ and hence also at $a$
 by continuity.
\end{proof}

\begin{remark}
The preceding proof also gives an exact expression for the
remainder in \eqref{L}. Indeed, setting
$$
 D(\theta)=2L(\theta)-(\mu-n+2)|W(\theta)|^2,
$$
it holds
$$
 -D'(\theta)=2(3\mu-n+2)(J-\sin\theta)J'+2(\mu-n+2)(\cos R-P)\sin\theta .
$$
Since $D(R^-)=0$, It holds that
$$
 D(\theta)=2(3\mu-n+2)
   \int_\theta^R(J(s)-\sin s)J'(s)\,ds+2(\mu-n+2)
   \int_\theta^R(\cos R-P(s))\sin s\,ds
 \geq0 .
$$
In particular, if $R<{\pi\over 2}$, then $D(\theta)>0$ for
$0\leq\theta<R$, whereas $D\equiv0$ if $R={\pi\over 2}$.
\end{remark}

\section{An integral estimate for the Poisson equation}\label{sect:3}

We now estimate the contribution of $Y$ in \eqref{test}. Recall that \(a\) is a unit normal vector to \(\Pi\) and \(a\cos R\in\Pi\), where
$\Pi=\{z\in\mathbb R^{n+1}:a\cdot z=\cos R\}$ is the Euclidean hyperplane containing \(\partial B:=\{x\in\mathbb S^n:a\cdot x=\cos R\}\). 
The signed Euclidean distance from \(x\) to \(\Pi\) is
$$
d_{\Pi}(x)=a\cdot(x-a\cos R)
=a\cdot x-\cos R
=\cos\theta-\cos R.
$$
In particular,
$$
d_{\Pi}(x)
\begin{cases}
>0,&x\in B,\\
=0,&x\in\partial B,\\
<0,&x\in\mathbb S^n\setminus\overline B.
\end{cases}
$$

We set
\begin{equation}\label{fM}
 \begin{aligned}
 f&=\chi_\Om-\chi_B,\\
 M&=\int_{\Sn}|\cos\theta-\cos R|\,|f|\ds
    =-\int_{\Sn}f\cos\theta\ds .
 \end{aligned}
\end{equation}
Indeed, $f\leq0$ for $\theta<R$ and $f\geq0$ for $\theta>R$,
so that $(\cos\theta-\cos R)f\leq0$. The last equality in
\eqref{fM} then follows from $\int_{\Sn}f\ds=0$.
Since $f\in L^\infty(\Sn)$, the elliptic regularity implies that
the solution $\psi$ of \eqref{Poisson} belongs to $W^{2,p}(\Sn)$
for every $1<p<\infty$. In particular,
$Y\in H^1(\Sn;\mathbb R^{n+1})$.

Our aim in this section is to prove
\begin{equation}\label{target}
 M+\int_{\Sn} f\,a\cdot Y\ds\geq\frac{2m}{3n}M.
\end{equation}
In Section~\ref{sect:4}, the left-hand side of \eqref{target}
will occur both in the estimate of $\Q_\Om(F)$ and in the
calculation of the mean of $F$.

%We use $\theta=d(a,x)$ for the distance to the center of $B$ and $r=d(x,y)$ for the distance between the two arguments of a radial kernel.
We define
$$
 (K*v)(x)=\int_{\Sn}K(d(x,y))v(y)\,d\sigma(y),
$$
and
\begin{equation}\label{k}
 k(r)=\frac{\displaystyle\int_0^r\sin^{n-1}s\,ds}{\sin^n r},
 \qquad G(r)=\int_0^{\pi-r} k(s)\sin s\,ds,
 \qquad 0<r<\pi .
\end{equation}
Then $k(0)={1\over n}$ and $G(\pi)=0$ by continuity. Moreover,
$$
 -\sin^{n-1}r\,G'(r)
 =\sin^n r\,k(\pi-r)
 =\int_r^\pi\sin^{n-1}s\,ds .
$$
It follows from \eqref{radialformulas} that
$\Delta_x G(d(x,y))=1$ away from $y$ and
$$
\lim_{r\to0^+}
 \big(-\ga\sin^{n-1}r\,G'(r)\big)
 =\ga\int_0^\pi\sin^{n-1}s\,ds=1.
$$
Since $G(r)=O(r^{2-n})$ for $n\geq3$ and
$G(r)=O(|\log r|)$ for $n=2$ as $r\rightarrow0^+$,
we have $G(d(\cdot,y))\in L^1(\Sn)$.
Integrating by parts on $\Sn\setminus B_{\epsilon}(y)$ and letting
$\epsilon\rightarrow0^+$, we obtain
$$
 -\Delta_x G(d(x,y))=\delta_y-1
$$
in the sense of distributions, where $\delta_y$ denotes the
Dirac mass at $y$ with respect to $d\sigma$.
Since $\int_{\Sn}f\ds=0$, we have
$$
 \Delta(-G*f)=f.
$$
Moreover, by Fubini's theorem and the rotational invariance of
$d\sigma$, we have $\int_{\Sn}(G*f)\ds=0$. Thus, by uniqueness
of the mean-zero solution of \eqref{Poisson},
$$
 \psi=-G*f.
$$

\begin{Lemma}\label{kernel}
 The function $k$ is strictly increasing on $(0,\pi)$ and satisfies
 \begin{equation}\label{kbound}
   k(0):=\lim_{r\to0^+}k(r)=\frac1n,\qquad
   [1+(n-1)\cos r]k(r)\leq1,\quad 0<r<\pi .
 \end{equation}
 Moreover, the kernel
 \begin{equation}\label{K}
    K(r)=(1-\cos r)k(\pi-r)+\frac13G(r)-\frac2n
 \end{equation}
 is strictly decreasing on $(0,\pi]$ and satisfies
 $K(r)>0$ for $0<r<\pi$ and $K(\pi)=0$.
\end{Lemma}

\begin{proof}
 It follows from \eqref{k} that $k(0)={1\over n}$ and
 \begin{equation}\label{kder}
    \sin r\,k'(r)=1-n\cos r\,k(r).
 \end{equation}
 When $1+(n-1)\cos r>0$, a direct calculation gives
 $$
 \frac{d}{dr}\left(\frac{\sin^n r}{1+(n-1)\cos r}\right)
    -\sin^{n-1}r
 =\frac{(n-2)(1-\cos r)\sin^{n-1}r}
 {[1+(n-1)\cos r]^2}\geq0 .
 $$
 Integrating from $0$ to $r$ yields
 $$
   \int_0^r\sin^{n-1}s\,ds
   \leq\frac{\sin^n r}{1+(n-1)\cos r},
 $$
 which proves \eqref{kbound} in this case. The bound is immediate
 when $1+(n-1)\cos r\leq0$. Since $k(r)>0$ and $\cos r<1$
 for $0<r<\pi$, we have
 $$
 n\cos r\,k(r)<[1+(n-1)\cos r]k(r)\leq1.
 $$
 Thus $k'(r)>0$ by \eqref{kder}.

 Using \eqref{kder} again, we obtain
 $$
 \sin r\,\frac{d}{dr}\big((1+\cos r)k(r)\big)
  =(1+\cos r)\big(1-[1+(n-1)\cos r]k(r)\big)\geq0 .
 $$
 Replacing $r$ by $\pi-r$ shows that $(1-\cos r)k(\pi-r)$
 is nonincreasing in $r$. Since
 $$
    G'(r)=-k(\pi-r)\sin r<0,\qquad 0<r<\pi,
 $$
 it follows that $K$ is strictly decreasing on $(0,\pi]$.
 Finally, we have $K(r)>0$ for $0<r<\pi$ due to 
 $$
   K(\pi)=2k(0)+\frac13G(\pi)-\frac2n=0.
 $$
\end{proof}

Note that
$$
 |G'(r)|=O(r^{1-n}),\qquad
 (1-\cos r)k(\pi-r)=O(r^{2-n})\quad \text{as}\quad r\rightarrow0^+.
 $$
This implies
$$
 |G(r)|+|K(r)|=
 \begin{cases}
 O(r^{2-n}),&n\geq3,\\
 O(|\log r|),&n=2.
 \end{cases}
$$
Thus $G$, $K$ and $|G'|$ are integrable with respect to
$\sin^{n-1}r\,dr$ on $(0,\pi)$. In particular,
$G(d(\cdot,y))\in W^{1,1}(\Sn)$ and
$K(d(\cdot,y))\in L^1(\Sn)$ for every $y\in\Sn$.
This justifies the use of Fubini's theorem and weak
differentiation of the convolutions involving $G$ below.

Consider the potentials
\begin{equation}\label{uv}
   u=G*\chi_B,\qquad v=G*(\chi_B\cos\theta).
\end{equation}
Let \(T\in SO(n+1)\) satisfy \(Ta=a\). Then \(T(B)=B\) and
$$
d(Tx,Ty)=d(x,y),\qquad a\cdot Ty=a\cdot y.
$$
We set the change of variables \(y=Tz\), then it holds
$$
\begin{aligned}
u(Tx)
&=\int_B G(d(Tx,y))\,d\sigma(y)\\
&=\int_B G(d(Tx,Tz))\,d\sigma(z)\\
&=\int_B G(d(x,z))\,d\sigma(z)=u(x),
\end{aligned}
$$
Similarly,
$$
v(Tx)=v(x).
$$

We now give the following result.

\begin{Lemma}\label{pot}
 Let $b_R=\int_B\cos\theta\ds=\frac{\ga}{n}\sin^n R$. Then
 \begin{equation}\label{uvder}
 \begin{aligned}
 -u'(\theta)&=
 \begin{cases}
    (1-m)k(\theta)\sin\theta,&0<\theta<R,\\
    mk(\pi-\theta)\sin\theta,&R<\theta<\pi,
 \end{cases}\\[2pt]
 -v'(\theta)&=
 \begin{cases}
    \left(\dfrac1n-b_Rk(\theta)\right)\sin\theta,
       &0<\theta<R,\\
    b_Rk(\pi-\theta)\sin\theta,&R<\theta<\pi.
 \end{cases}
 \end{aligned}
 \end{equation}
 In particular, for $0\leq\theta\leq\pi$, it holds that
 \begin{equation}\label{uvbounds}
 \begin{aligned}
  0\leq-u'(\theta)
  &\leq(1-m)k(R)\sin\theta\leq\sin\theta,\\
  \frac{b_R}{n}\sin\theta
  &\leq-v'(\theta)\leq\frac{\sin\theta}{n}.
 \end{aligned}
 \end{equation}
 Moreover,
 \begin{equation}\label{means}
 \begin{aligned}
   \int_\Om\psi\ds+\int_{\Sn}|\nabla\psi|^2\ds
      &\leq(1-m)k(R)M\leq(1-m)M,\\
   \int_B\psi\cos\theta\ds
      &\geq\frac{b_R}{n}M.
 \end{aligned}
 \end{equation}
\end{Lemma}
\begin{proof}
 The potentials $u$ and $v$ satisfy
 $$
    -\Delta u=\chi_B-m,\qquad
    -\Delta v=\chi_B\cos\theta-b_R.
 $$
By use of \eqref{radialformulas}, 
we have
\begin{eqnarray*}
-(\sin^{n-1}\theta\,u')'
&=&(\chi_B-m)\sin^{n-1}\theta,\\
-(\sin^{n-1}\theta\,v')'
&=&(\chi_B\cos\theta-b_R)\sin^{n-1}\theta.
\end{eqnarray*}
Note that
$$
\lim_{\theta\to0^+}\sin^{n-1}\theta\,u'(\theta)
=\lim_{\theta\to\pi^-}\sin^{n-1}\theta\,u'(\theta)=0.
$$
For \(0<\theta<R\), integrating above two equalities from \(0\) to \(\theta\), respectively, there are
\begin{eqnarray*}
-\sin^{n-1}\theta\,u'(\theta)
&=&(1-m)\int_0^\theta\sin^{n-1}s\,ds\\
&=&(1-m)k(\theta)\sin^n\theta,
\end{eqnarray*}
and
\begin{eqnarray*}
-\sin^{n-1}\theta\,v'(\theta)
&=&\int_0^\theta(\cos s-b_R)\sin^{n-1}s\,ds\\
&=&\frac{\sin^n\theta}{n}
-b_R\int_0^\theta\sin^{n-1}s\,ds\\
&=&\left(\frac1n-b_Rk(\theta)\right)\sin^n\theta.
\end{eqnarray*}
For \(R<\theta<\pi\), we integrate from \(\theta\) to \(\pi\) to get
\begin{eqnarray*}
-\sin^{n-1}\theta\,u'(\theta)
&=&m\int_\theta^\pi\sin^{n-1}s\,ds\\
&=&m\int_0^{\pi-\theta}\sin^{n-1}s\,ds\\
&=&mk(\pi-\theta)\sin^n\theta,
\end{eqnarray*}
and 
\begin{eqnarray*}
-\sin^{n-1}\theta\,v'(\theta)
&=&b_R\int_\theta^\pi\sin^{n-1}s\,ds\\
&=&b_Rk(\pi-\theta)\sin^n\theta.
\end{eqnarray*}
Dividing both sides of above two equalities by \(\sin^{n-1}\theta\) gives \eqref{uvder}.

 since
 $$
   mk(\pi-R)=(1-m)k(R),\qquad
   b_Rk(R)=\frac mn,\qquad
   b_Rk(\pi-R)=\frac{1-m}{n},
 $$
 The two expressions for each derivative agree at $\theta=R$.
 By Lemma~\ref{kernel}, $k$ is nondecreasing and
 $k(0)={1\over n}$. Moreover, $k(R)\leq1$ since $R\leq{\pi\over 2}$.
 Thus the bounds for $-u'$ follow immediately.

 For $0<\theta<R$, we have
 $$
 \frac{b_R}{n}\leq\frac{1-m}{n}
 =\frac1n-b_Rk(R)
 \leq\frac1n-b_Rk(\theta)\leq\frac1n,
 $$
 where we have used $b_R\leq m\leq1-m$.
 For $R<\theta<\pi$, it holds that
 $$
 \frac{b_R}{n}\leq b_Rk(\pi-\theta)
 \leq b_Rk(\pi-R)=\frac{1-m}{n}\leq\frac1n.
 $$
 This proves \eqref{uvbounds} by continuity.

 Integrating the bounds for $-u'$ in \eqref{uvbounds},
 we obtain
 $$
 |u(\theta)-u(R)|
 \leq(1-m)k(R)|\cos\theta-\cos R|.
 $$
 By the symmetry of the Green function, \eqref{Poisson}
 and $\int_{\Sn}f\ds=0$, we derive
 \begin{eqnarray*}
 \int_\Om\psi\ds+\int_{\Sn}|\nabla\psi|^2\ds
 &=&\int_B\psi\ds\\
 &=&-\int_{\Sn}f\big(u(\theta)-u(R)\big)\ds\\
 &\leq&(1-m)k(R)M\\
 &\leq&(1-m)M.
 \end{eqnarray*}

 Similarly, integrating the lower bound for $-v'$ gives
 $$
 |v(\theta)-v(R)|
 \geq\frac{b_R}{n}|\cos\theta-\cos R|.
 $$
 Since $v$ is nonincreasing and
 $f(\cos\theta-\cos R)\leq0$, we conclude that
 \begin{eqnarray*}
 \int_B\psi\cos\theta\ds
 &=&-\int_{\Sn}f\big(v(\theta)-v(R)\big)\ds\\
 &=&\int_{\Sn}|f|\,|v(\theta)-v(R)|\ds\\
 &\geq&\frac{b_R}{n}
   \int_{\Sn}|f|\,|\cos\theta-\cos R|\ds\\
 &=&\frac{b_R}{n}M.
 \end{eqnarray*}
 This completes the proof.
\end{proof}

The next lemma reduces the quadratic expression in $f$ in
\eqref{target} to an integral that is linear in $f$.

\begin{Lemma}\label{reduction}
 Let $K$ be given by \eqref{K} and set
 \begin{equation}\label{H}
  H(\theta)=\cos\theta\,(K*\chi_B)(x)+\big(K*(\chi_B\cos\theta)\big)(x).
 \end{equation}
 Then
 \begin{equation}\label{reduced}
  -\int_{\Sn} f\,a\cdot Y\ds=\int_{\Sn} f\cos\theta\,(K*f)\ds\leq-\int_{\Sn} f\big(H(\theta)-H(R)\big)\ds.
 \end{equation}
\end{Lemma}

\begin{proof}
 Write $\theta_x=d(a,x)$, $\theta_y=d(a,y)$ and $r=d(x,y)$.
 Since $x\cdot y=\cos r$ and $G'(r)=-\sin r\,k(\pi-r)$,
it holds
 $$
  \nabla_xG(r)=k(\pi-r)(y-x\cos r),\qquad r\in(0,\pi).
 $$
 Direct computations give
 \begin{equation}\label{pair}
  a\cdot\big(\nabla_xG(r)+\nabla_yG(r)\big)
   =(\cos\theta_x+\cos\theta_y)(1-\cos r)k(\pi-r).
 \end{equation}

By use of $\psi=-G*f$ in \eqref{test}, it holds
\begin{eqnarray*}
 -\int_{\Sn} f\,a\cdot Y\ds&=&\int_{\Sn} f\,a\cdot\left(\nabla(G*f)+\frac13(G*f)x\right)\ds\\
 &=&\int_{\Sn}\int_{\Sn}f(x)f(y)\left(a\cdot\nabla_xG(r)+\frac13G(r)\cos\theta_x\right)d\sigma(y)d\sigma(x),
 \end{eqnarray*} 
 similarly, interchanging $x$ and $y$, 
$$
 -\int_{\Sn} f\,a\cdot Y\ds=\int_{\Sn}\int_{\Sn}f(x)f(y)\left(a\cdot\nabla_yG(r)+\frac13G(r)\cos\theta_y\right)d\sigma(y)d\sigma(x).
$$
 Summing up above two equalities and taking the arithmetic mean, then substituting \eqref{K} and \eqref{pair} into it to get 
 \begin{eqnarray*} 
&&-\int_{\Sn} f\,a\cdot Y\ds\\
&=&\frac12\int_{\Sn}\int_{\Sn}f(x)f(y)\Big\{a\cdot\big(\nabla_xG(r)+\nabla_yG(r)\big)+\frac13G(r)(\cos\theta_x+\cos\theta_y)\Big\}d\sigma(y)d\sigma(x)\\
 &=&\frac12\int_{\Sn}\int_{\Sn}f(x)f(y)
 (\cos\theta_x+\cos\theta_y)\left((1-\cos r)k(\pi-r)+\frac13G(r)\right)d\sigma(y)d\sigma(x)\\
 &=&\frac12\int_{\Sn}\int_{\Sn}f(x)f(y)(\cos\theta_x+\cos\theta_y)\left(K(r)+\frac2n\right)d\sigma(y)d\sigma(x),
\end{eqnarray*}
where the constant term vanishes due to $\int_{\Sn}f\ds=0$.
By the symmetry of $K(d(x,y))$ with respect to $x$ and $y$,
we derive
\begin{eqnarray*}
 -\int_{\Sn}f\,a\cdot Y\ds
 &=&\frac12\int_{\Sn}\int_{\Sn}f(x)f(y)
 (\cos\theta_x+\cos\theta_y)K(r)\,d\sigma(y)d\sigma(x)\\
 &=&\int_{\Sn}f(x)\cos\theta_x
 \left(\int_{\Sn}K(r)f(y)\,d\sigma(y)\right)d\sigma(x)\\
 &=&\int_{\Sn}f\cos\theta\,(K*f)\ds.
\end{eqnarray*}

 To prove the inequality in (\ref{reduced}), we use the identity
$$
 (\cos\theta)_+=\int_0^{\pi/2}\chi_{B_s(a)}(x)\sin s\,ds.
 $$
 For $s\in(0,\pi/2)$, set $E_s=\Om\cap B_s(a)$ and let
$E_s^*=B_{r_s}(a)$ be its spherical rearrangement about $a$.
Since
\[
 \sigma(B_{r_s}(a))=\sigma(E_s)
 \leq\min\{\sigma(B),\sigma(B_s(a))\},
\]
we have $r_s\leq\min\{R,s\}$ by the strict monotonicity of
the volume of geodesic balls with respect to their radii.
Consequently,
\[
 E_s^*\subseteq B_{\min\{R,s\}}(a)=B\cap B_s(a).
\]
 
Upon Lemma~\ref{kernel}, the layer-cake representation
\[
 (\cos\theta)_+=\int_0^{\pi/2}
 \chi_{B_s(a)}(x)\sin s\,ds
\]
and Fubini's theorem, we derive
\begin{eqnarray}\label{yan0-1}
 \int_\Om\cos\theta\,(K*\chi_\Om)\ds
 &\leq&\int_\Om(\cos\theta)_+(K*\chi_\Om)\ds\nonumber\\
 &=&\int_0^{\pi/2}\sin s
       \int_{E_s}(K*\chi_\Om)\ds\,ds\nonumber\\
 &\leq&\int_0^{\pi/2}\sin s
       \int_{E_s^*}(K*\chi_B)\ds\,ds\nonumber\\
 &\leq&\int_0^{\pi/2}\sin s
       \int_{B\cap B_s(a)}(K*\chi_B)\ds\,ds\nonumber\\
 &=&\int_B(\cos\theta)_+(K*\chi_B)\ds\nonumber\\
 &=&\int_B\cos\theta\,(K*\chi_B)\ds,
\end{eqnarray}
where we have used the spherical rearrangement inequality
of Baernstein and Taylor \cite{BT} (Lemma~\ref{BT} in the
Appendix), the inclusion $E_s^*\subseteq B\cap B_s(a)$ and
the fact that $\cos\theta\geq0$ on $B$.
Here the rearrangement inequality is applied first to
$K_N=\min\{K,N\}$, and the desired inequality follows by
letting $N\to\infty$ and using the monotone convergence theorem.

Furthermore, 
substituting $\chi_\Om=\chi_B+f$ into the
left-hand side of \eqref{yan0-1}, by (\ref{H}) and the symmetry of $K$, it holds
\begin{eqnarray*}
 0&\geq&\int_{\Sn}f\cos\theta\,(K*f)\ds
 +\int_{\Sn}f\cos\theta\,(K*\chi_B)\ds+\int_{\Sn}f\big(K*(\chi_B\cos\theta)\big)\ds\\
 &=&\int_{\Sn}f\cos\theta\,(K*f)\ds
 +\int_{\Sn}fH(\theta)\ds,
\end{eqnarray*}
where the common term on both sides is cancelled.

Since $\int_{\Sn}f\ds=0$, it holds
$$
 \int_{\Sn}fH(\theta)\ds=\int_{\Sn}f\big(H(\theta)-H(R)\big)\ds,
$$
which proves \eqref{reduced}.

\end{proof}

The sign of $(\cos\theta-\cos R)f$ allows us to use a single
comparison with the boundary value $H(R)$ both inside and outside $B$.

\begin{proposition}\label{moment}
 For $0\leq\theta\leq\pi$ and $\theta\neq R$, there is
 \begin{equation}\label{secant}
     \frac{H(\theta)-H(R)}{\cos\theta-\cos R}
          \leq 1-\frac{2m}{3n}.
 \end{equation}
 Consequently, \eqref{target} holds for every $a\in\Sn$.
\end{proposition}
\begin{proof}
 We now derive a representation formula for $H$ in terms
of the potentials $u$ and $v$ defined in \eqref{uv}. We integrate \eqref{pair} over $y\in B$ to derive the contribution
of the first term in \eqref{K} to \eqref{H}. Since $u$ is
radial with respect to $a$ and
$a\cdot\nabla\theta=-\sin\theta$, the $x$-gradient contributes
$$
 \int_B a\cdot\nabla_xG(r)\,d\sigma(y)
 =a\cdot\nabla u
 =-\sin\theta\,u'(\theta).
$$
Note that 
$$
 \nabla_y(\cos\theta_y-\cos R)_+=\chi_B(y)(a-y\cos\theta_y),\quad y\cdot\nabla_yG(r)=0.
 $$
 Note that
$\nabla_y(\cos\theta_y-\cos R)_+
=\chi_B(y)(a-y\cos\theta_y)$ and $y\cdot\nabla_yG(r)=0$.  For the $y$-gradient, since
$|\nabla_yG(r)|\in L^1(\Sn)$,
we apply Green's formula and the dominated convergence theorem to derive
\begin{eqnarray*}
 \int_B a\cdot\nabla_yG(r)\,d\sigma(y)
 &=&\int_{\Sn}\nabla_yG(r)\cdot
 \nabla_y(\cos\theta_y-\cos R)_+\,d\sigma(y)\\
 &=&(\cos\theta-\cos R)_+
 -\int_{\Sn}(\cos\theta_y-\cos R)_+\,d\sigma(y)\\
 &=&(\cos\theta-\cos R)_+-b_R+m\cos R,
\end{eqnarray*}
where $\theta=\theta_x$, the use of Green's formula is justified by approximating
the positive part by smooth functions with derivatives bounded
by $1$.

Let $H_0(\theta)=H(\theta)-\tfrac13 u(\theta)\cos\theta$. It holds
 \begin{equation}\label{Hformula}
 H_0(\theta)
  =-\sin\theta\,u'(\theta)+(\cos\theta-\cos R)_+
                -\int_{\Sn}(\cos\theta-\cos R)_+\ds+\tfrac13v(\theta)-\tfrac2n(m\cos\theta+b_R).
 \end{equation}
 We notice that the contribution of the constant term $-{2\over n}$ to \(H(\theta)\) is $-\frac2n(m\cos\theta+b_R)$.
Thus its contribution to the difference quotient is
$$
\frac{-\frac2n(m\cos\theta+b_R)
+\frac2n(m\cos R+b_R)}
{\cos\theta-\cos R}
=-\frac{2m}{n},
$$
Furthermore, since
$$
\min_{0<r\leq\pi}
\left((1-\cos r)k(\pi-r)+\frac13G(r)\right)
=2k(0)=\frac2n,
$$
$-{2\over n}$ is the largest constant that can be subtracted while preserving the nonnegativity of \(K\).
 
 By \eqref{radialformulas} and $\Delta u=m-\chi_B$, we derive
$$
 (-\sin\theta\,u')'=(n-2)\cos\theta\,u'+(\chi_B-m)\sin\theta.
$$
Since
$$
 \frac{d}{d\theta}(\cos\theta-\cos R)_+
 =-\chi_B\sin\theta,\qquad \theta\neq R,
$$
the term $\chi_B\sin\theta$ cancels with the derivative of
$(\cos\theta-\cos R)_+$. Hence, for $\theta\neq R$, it holds
\begin{equation}\label{Hder}
 H_0'(\theta)
 =-\left(m-\frac{2m}{n}\right)\sin\theta
 +(n-2)\cos\theta\,u'(\theta)+\frac13v'(\theta).
\end{equation}
By \eqref{uvder}, $H_0$ is continuous across $\theta=R$
and its one-sided derivatives agree there. Thus
$H_0\in C^1((0,\pi))$, and \eqref{Hder} holds throughout
$(0,\pi)$.

 Set $\alpha=\min\{\theta,R\}$. By \eqref{uvder} and the
 monotonicity of $k$, we have
 $$
  0\leq-u'(\theta)\leq(1-m)k(\alpha)\sin\theta .
 $$
 Since $\cos\theta\leq\cos\alpha$ and $\cos\alpha\geq0$, the term $-\cos\theta\,u'$ can be controlled by $(1-m)\cos\alpha\,k(\alpha)\sin\theta$.
 Moreover, \eqref{kbound} implies
 $$
 1-(n-2)\cos\alpha\,k(\alpha)\geq(1+\cos\alpha)k(\alpha)\geq k(\alpha).
 $$
 Note that $-v'\leq\sin\theta/n$. Then we substitute it into \eqref{Hder} to get
 \begin{equation}\label{Hpoint}
  -H_0'(\theta)\leq\left(1-(1-m)k(\alpha)-\frac{2m-1/3}{n}\right)\sin\theta.
 \end{equation}

 We next bound $u(R)$. Let
 $$
 I_R=\int_0^R k(s)\sin s\,ds=G(\pi-R).
 $$
 Every point in $B$ is at distance at least $\pi-R$ from $-a$.
 Since $G$ is nonincreasing, $u(\pi)\leq m I_R$. We integrate
 \eqref{uvder} outside $B$ and reflecting about $\pi/2$ to find
 \begin{eqnarray*}
 u(R)&=&u(\pi)+m\int_0^{\pi-R} k(s)\sin s\,ds\\
 &\leq&2m I_R
     +m\int_R^{\pi/2}\big(k(s)+k(\pi-s)\big)\sin s\,ds\\
 &\leq&2m I_R+k(R)\cos R\\
 &\leq&2m I_R+\frac1n .
 \end{eqnarray*}
 Indeed, for $R\leq s\leq\pi/2$, by \eqref{kbound}, we have
 $$
 m\big(k(s)+k(\pi-s)\big)=\frac{m}{\ga\sin^n s}\leq\frac{m}{\ga\sin^n R}=k(R),
 $$
 and $n\cos R\,k(R)\leq1$.

 %To integrate the derivative bounds on either side of $\partial B$, 
Let $A_\theta$ denote the interval with endpoints
$\theta$ and $R$. For $\theta\neq R$ and any absolutely
continuous function $w$ on $A_\theta$, we have
$$
 \frac{w(\theta)-w(R)}{\cos\theta-\cos R}
 =\frac{-\int_{A_\theta}w'(s)\,ds}{\int_{A_\theta}\sin s\,ds}.
$$
Accordingly, we introduce the weighted average
$$
 \overline{k}=\overline{k}(\theta)
 :=\frac{\int_{A_\theta}k(\min\{s,R\})\sin s\,ds}
         {\int_{A_\theta}\sin s\,ds}.
$$
If $\theta>R$, this is $\overline{k}\equiv k(R)$. If $\theta<R$, the weighted
 average of $k$ over $(\theta,R)$ is at least its weighted average
 over $(0,R)$ due to $k$ being nondecreasing. Thus, we have
 \begin{equation}\label{kavg}
   \overline k\geq\frac{I_R}{1-\cos R}\geq I_R,\qquad
   \overline k\geq\frac1n .
 \end{equation}

Note that the bound of $-u'$. We integrate \eqref{Hpoint} to derive
 \begin{eqnarray*}
  \frac{H_0(\theta)-H_0(R)}{\cos\theta-\cos R}
     &\leq& 1-(1-m)\overline k-\frac{2m-1/3}{n},\\
  0\leq\frac{u(\theta)-u(R)}{\cos\theta-\cos R}
     &\leq&(1-m)\overline k .
 \end{eqnarray*}
 For the remaining term in $H$, it holds
 \begin{eqnarray*}
 \frac{u(\theta)\cos\theta-u(R)\cos R}{\cos\theta-\cos R}
   &=&u(R)+\cos\theta\,\frac{u(\theta)-u(R)}{\cos\theta-\cos R}\\
   &\leq& 2m I_R+\frac1n+(1-m)\overline k .
 \end{eqnarray*}
 Thus, upon \eqref{kavg} and $m\leq1/2$, we combine with those estimates to derive
 \begin{eqnarray*}
 3\left(1-\frac{H(\theta)-H(R)}{\cos\theta-\cos R}\right)
 &\geq& 2(1-m)\overline k-2m I_R+\frac{6m-2}{n}\\
 &\geq& 2(1-2m)\overline k+\frac{6m-2}{n}
 \geq \frac{2m}{n},
 \end{eqnarray*}
 which gives \eqref{secant}. 
 Furthermore, by use of \eqref{reduced}, we multiply \eqref{secant} by the nonnegative weight
$-(\cos\theta-\cos R)f=|\cos\theta-\cos R|\,|f|$
and integrating over $\Sn$, it follows from \eqref{reduced}
and \eqref{fM} that
$$
 -\int_{\Sn} f\,a\cdot Y\ds
 \leq-\int_{\Sn}f\big(H(\theta)-H(R)\big)\ds
 \leq\left(1-\frac{2m}{3n}\right)M.
$$
Consequently,
$$
 M+\int_{\Sn}f\,a\cdot Y\ds
 \geq\frac{2m}{3n}M,
$$
which is \eqref{target}. This completes the proof.
\end{proof}

\begin{remark}
 If $\sigma(\Om\sym B)>0$, then the inequality in
 \eqref{reduced} is strict. Indeed, the function
 $s\mapsto\sigma(B\cap B_s(a))-\sigma(E_s)$
 is continuous and nonnegative, and its value at $s=R$ is
 $\sigma(B\setminus\Om)=\frac12\sigma(\Om\sym B)>0$.
 Thus $E_s^*$ is a proper subset of $B\cap B_s(a)$ up to a
 set of positive measure for a set of values of $s$ of positive
 measure. Since $K*\chi_B>0$ on $\Sn$, the assertion follows.
\end{remark}

\begin{remark}\label{choice}
 We now explain the choice of ${1\over3}$ in \eqref{test}. If we take
 $$
 Y=\nabla\psi+\delta\psi x
 $$ 
 with $\delta\geq0$ and replace ${1\over3}$
 by $\delta$ in the definition of $K$, the same argument gives
 $$
 1-\frac{H(\theta)-H(R)}{\cos\theta-\cos R}\geq
   (1-\delta)(1-m)\overline k-2\delta m I_R+\frac{2m-2\delta}{n}.
 $$
Note that $I_R\leq\overline k$ in \eqref{kavg} and
$$
\frac{\partial}{\partial m}
\big(1-\delta-(1+\delta)m\big)=-(1+\delta)<0.
$$
This implies 
$$
\min_{0<m\leq1/2}
\big(1-\delta-(1+\delta)m\big)
=\frac{1-3\delta}{2}.
$$
Thus this coefficient is nonnegative precisely when
$0\leq\delta\leq\frac13$.
We can see below that this choice also gives a
 strictly negative term in the estimate of $\Q_\Om(F)$.
\end{remark}

\section{Proof of Theorem \ref{T1}}\label{sect:4}

In this section, we first establish the estimates for $F$ defined in
\eqref{test}, then we determine $a\in\Sn$ and $s\geq0$ in such a way
that $\int_\Om(F+sx)\ds=0$.

\begin{Lemma}\label{energy}
 Let $D=B\setminus\Om$. For any $a\in\Sn$, we have
 \begin{equation}\label{square}
 \Q_\Om(F)\leq
 -\frac{4\mu m\cos R}{3n}M-\frac1{18}\norm{\nabla\psi}^2-(2\mu-n+2)\int_D
       \left|W+\frac{\mu}{2\mu-n+2}Y\right|^2\ds.
 \end{equation}
\end{Lemma}

\begin{proof}
 Let us first estimate the Dirichlet integral of $Y$. Regarding
 $\nabla\psi$ as an $\Rn$-valued function, we have, for
 $\xi\in T_x\Sn$,
 $$
  dY(\xi)=\nabla^2\psi(\xi)+\frac13\psi\xi-\frac23(\nabla\psi\cdot\xi)x.
 $$
 where the normal component of $d(\nabla\psi)(\xi)$ is
 $-(\nabla\psi\cdot\xi)x$. It follows that
 \begin{equation}\label{xy}
 \begin{aligned}
 q(x,Y)&=f+\frac{n-\mu}{3}\psi,\\
 |\nabla Y|^2&=|\nabla^2\psi|^2+\frac23\psi f
                   +\frac n9\psi^2+\frac49|\nabla\psi|^2.
 \end{aligned}
 \end{equation}
 
 Since $\int_{\Sn}\psi\ds=0$, by the Poincar\'e inequality on $\Sn$, it holds
 \begin{equation}\label{ybound}
 \int_{\Sn}|Y|^2\ds
 =\int_{\Sn}\left(|\nabla\psi|^2+\frac19\psi^2\right)\ds
 \leq\left(1+\frac1{9n}\right)\norm{\nabla\psi}^2 .
 \end{equation}
 Recall that the integrated Bochner formula on $\Sn$
 $$
\int_{\mathbb S^n}|\nabla^2\psi|^2\,d\sigma
=\int_{\mathbb S^n}|\Delta\psi|^2\,d\sigma
-(n-1)\int_{\mathbb S^n}|\nabla\psi|^2\,d\sigma,\quad \forall \psi\in H^2(\mathbb S^n).
$$
By use of it and
the fact that $\Delta\psi=f$, we obtain
$$
 \int_{\Sn}|\nabla^2\psi|^2\ds
 =\int_{\Sn}f^2\ds-(n-1)\norm{\nabla\psi}^2,
$$
where $\nabla^2\psi$ denotes the Riemannian Hessian of $\psi$.
The identity holds for every $\psi\in H^2(\Sn)$ by the
density of $C^\infty(\Sn)$ in $H^2(\Sn)$. 
 
 Noting
 that $\int_{\Sn}f^2\ds=2\sigma(D)$ and
 $\int_{\Sn}f\psi\ds=-\norm{\nabla\psi}^2$, we deduce from \eqref{xy}
 that
 \begin{equation}\label{dy}
 \begin{aligned}
 \int_{\Sn}|\nabla Y|^2\ds
 &=2\sigma(D)-\left(n-\frac79\right)\norm{\nabla\psi}^2
       +\frac n9\norm{\psi}^2\\
 &\leq2\sigma(D)-\left(n-\frac89\right)\norm{\nabla\psi}^2 .
 \end{aligned}
 \end{equation}

 We next estimate the terms involving $X$. By \eqref{weak}, for
 $V\in H^1(\Sn;\Rn)$ we have
 \begin{equation}\label{change}
 \begin{aligned}
 \Q_\Om(X,V)
 &=\int_{\Om\setminus B}q(X,V)\ds-\int_D q(X,V)\ds\\
 &=\int_{\Sn} f q(x-a\cos R,V)\ds-\int_D q(W,V)\ds .
 \end{aligned}
 \end{equation}
 Taking $V=X$ in the first equality and using
 $q(x-a\cos R)=n-\mu(1-2\cos R\cos\theta+\cos^2 R)$, we obtain
 \begin{equation}\label{XX}
 \Q_\Om(X)=-2\mu M\cos R+\int_D\big(q(x-a\cos R)-q(X)\big)\ds.
 \end{equation}
 Taking $V=Y$ in the second equality of \eqref{change} and using
 \eqref{xy}, we get
 \begin{equation}\label{XY}
 \Q_\Om(X,Y)=2\sigma(D)+\frac{\mu-n}{3}\norm{\nabla\psi}^2+\mu\cos R\int_{\Sn}f\,a\cdot Y\ds-\int_D q(W,Y)\ds.
 \end{equation}

 To estimate $\Q_\Om(Y)$, we use the fact that $D$ is disjoint
 from $\Om$. More precisely,
$$
 \Q_\Om(Y)\leq\int_{\Sn}|\nabla Y|^2\ds-\int_D|\nabla Y|^2\ds-\mu\int_\Om|Y|^2\ds .
 $$
 Combining this inequality with \eqref{dy}--\eqref{XY} and using
 $F=X-Y$, we have
 \begin{eqnarray*}
 \Q_\Om(F)
 &\leq&-2\mu\cos R\left(M+\int_{\Sn}f\,a\cdot Y\ds\right)-\left(\frac{2\mu+n}{3}-\frac89\right)\norm{\nabla\psi}^2\\
 &&+\int_D\big(q(x-a\cos R)-q(X)-2+2q(W,Y)-|\nabla Y|^2\big)\ds-\mu\int_\Om |Y|^2\ds.
 \end{eqnarray*}
 Observe that the constant $-2$ in the integral over $D$ comes
 from $2\sigma(D)-4\sigma(D)$. Since
$$
  2q(W,Y)-|\nabla Y|^2
  =|\nabla W|^2-|\nabla W-\nabla Y|^2-2\mu W\cdot Y,
$$
it follows from \eqref{error1}, Proposition~\ref{moment} and
$\cos R\geq0$ that
\begin{eqnarray*}
 \Q_\Om(F)
 &\leq&-\frac{4\mu m\cos R}{3n}M-\left(\frac{2\mu+n}{3}-\frac89\right)\norm{\nabla\psi}^2\\
 &&-\int_D\big((2\mu-n+2)|W|^2+2\mu W\cdot Y\big)\ds\\
 &&-\int_D|\nabla W-\nabla Y|^2\ds-\mu\int_\Om|Y|^2\ds .
\end{eqnarray*}
Completing the square, we have
\begin{equation*}
 -(2\mu-n+2)|W|^2-2\mu W\cdot Y
 =-(2\mu-n+2)
 \left|W+\frac{\mu}{2\mu-n+2}Y\right|^2
 +\frac{\mu^2}{2\mu-n+2}|Y|^2.
\end{equation*}
Using \eqref{ybound} and dropping the last two nonpositive
terms, it holds
$$
 \Q_\Om(F)\leq
 -\frac{4\mu m\cos R}{3n}M-d(\mu)\norm{\nabla\psi}^2-(2\mu-n+2)\int_D
 \left|W+\frac{\mu}{2\mu-n+2}Y\right|^2\ds,
$$
where
$$
 d(\mu)=\frac{2\mu+n}{3}-\frac89
        -\left(1+\frac1{9n}\right)
        \frac{\mu^2}{2\mu-n+2}.
$$
Finally, we note that
$$
 \frac{d}{d\mu}\left(\frac{\mu^2}{2\mu-n+2}\right)
 =\frac12-\frac{(n-2)^2}{2(2\mu-n+2)^2}
 \leq\frac12 .
$$
Thus
$$
 d'(\mu)\geq\frac23-\frac12\left(1+\frac1{9n}\right)
 =\frac16-\frac1{18n}\geq\frac5{36}.
$$
Since $\mu\geq n\geq2$, we conclude that
$$
 d(\mu)\geq d(n)=\frac{9n-16}{9(n+2)}
 =\frac1{18}+\frac{17(n-2)}{18(n+2)}
 \geq\frac1{18}.
$$
This proves \eqref{square}.
\end{proof}

\begin{Lemma}\label{mean}
 For any $a\in\Sn$, we have
 \begin{equation}\label{mean1}
   \Q_\Om(F,x)\leq0,\qquad
   -a\cdot\int_\Om F\ds\geq\frac{2m}{3n}M .
 \end{equation}
\end{Lemma}

\begin{proof}
 It follows from \eqref{change} and
 $q(x-a\cos R,x)=n-\mu+\mu\cos R\cos\theta$ that
 $$
  \Q_\Om(X,x)=-\mu M\cos R-\int_D q(W,x)\ds .
 $$
 Since $\int_\Om f\ds=\sigma(\Om\setminus B)=\sigma(D)$,
 we obtain from \eqref{xy} that
 $$
  \Q_\Om(Y,x)=\sigma(D)-\frac{\mu-n}{3}\int_\Om\psi\ds.
 $$
 Hence, by \eqref{error2}, \eqref{means} and \eqref{rough},
 \begin{align*}
 \Q_\Om(F,x)
 &=-\mu M\cos R-\int_D(q(W,x)+1)\ds
      +\frac{\mu-n}{3}\int_\Om\psi\ds\\
 &\leq\left(-\mu\cos R+\frac{\mu-n}{3}\right)M
 \leq0 .
 \end{align*}

 To prove the second inequality, note that
 $a\cdot X=-(\cos R-\cos\theta)_+$. Since
 $\nabla\cos\theta=a-x\cos\theta$ and
 $x\cdot\nabla\psi=0$, testing \eqref{Poisson} with
 $(\cos\theta-\cos R)_+$ gives
 \begin{align*}
 \int_B a\cdot\nabla\psi\ds
  &=\int_{\Sn}\nabla(\cos\theta-\cos R)_+
        \cdot\nabla\psi\ds\\
  &=-\int_{\Sn}(\cos\theta-\cos R)_+ f\ds\\
  &=\int_D(\cos\theta-\cos R)\ds .
 \end{align*}
 Consequently, by \eqref{fM},
 \begin{eqnarray*}
 -a\cdot\int_\Om F\ds
 &=&\int_{\Om\setminus B}(\cos R-\cos\theta)\ds
   +\int_B a\cdot Y\ds
   +\int_{\Sn} f\,a\cdot Y\ds\\
 &=&M+\int_{\Sn} f\,a\cdot Y\ds
   +\frac13\int_B\psi\cos\theta\ds\geq\frac{2m}{3n}M,
 \end{eqnarray*}
 where we have used \eqref{means} and \eqref{target}.
\end{proof}

It follows from Lemmas~\ref{energy} and~\ref{mean} that,
for any $a\in\Sn$ and $s\geq0$,
\begin{equation}\label{energytest}
 \begin{aligned}
 \Q_\Om(F+sx)
 &=\Q_\Om(F)+2s\Q_\Om(F,x)-(\mu-n)ms^2\\
 &\leq\Q_\Om(F)
 \leq-\frac1{18}\norm{\nabla\psi}^2\leq0.
 \end{aligned}
\end{equation}

Now we give the proof of Theorem~\ref{T1}.

\begin{proof}[Proof of Theorem \ref{T1}]
Since equality clearly holds when $\Om$ is a geodesic ball,
it suffices to prove that
$$
\mu_1(\Om)<\mu_1(B_R),
$$
whenever $\Om$ is not a geodesic ball. Then it has $\sigma(\Om\sym B_R(a))>0$ for every $a\in\Sn$.
Indeed, two Lipschitz domains which coincide up to a set of
measure zero must coincide. 
%To see this, suppose that $x\in\Om_1\setminus\Om_2$. Since $\Om_1$ is open, there exists $r>0$ such that $B_r(x)\subset\Om_1$. If
%$x\notin\overline{\Om_2}$, then $B_r(x)\cap\Om_2=\emptyset$ for sufficiently small $r$. If $x\in\partial\Om_2$, the exterior cone condition gives
%$\sigma(B_r(x)\setminus\Om_2)>0$. In either case, $\sigma(\Om_1\setminus\Om_2)>0$, a contradiction.
%Interchanging $\Om_1$ and $\Om_2$ proves the assertion.
Hence $M>0$ and $\norm{\nabla\psi}>0$. By
Lemmas~\ref{energy} and~\ref{mean}, together with
$\Q_\Om(x)=(n-\mu)m\leq0$, we obtain
\begin{equation}\label{cone}
 \Q_\Om(F+sx)=\Q_\Om(F)+2s\Q_\Om(F,x)+s^2\Q_\Om(x)
    \leq\Q_\Om(F)<0
\end{equation}
for every $a\in\Sn$ and $s\geq0$. In particular, the strict
inequality also holds when $R={\pi\over 2}$, by the second term on
the right-hand side of \eqref{square}.

Let $b=\int_\Om x\ds$. We first consider the case $b\neq0$.
Set $e={b\over|b|}$ and
$$
   A(a)=-\int_\Om F\ds,\qquad a\in\Sn .
$$
We claim that $A$ is continuous. As the center $a$ varies,
$\chi_{B_R(a)}$ depends continuously on $a$ in $L^p(\Sn)$
for every $1<p<\infty$. By the elliptic estimates for
\eqref{Poisson} and the embedding
$W^{2,p}(\Sn)\hookrightarrow C^1(\Sn)$ for $p>n$, it follows
that $\psi$ depends continuously on $a$ in $C^1(\Sn)$.
Moreover, the map $X$ in \eqref{X} is continuous in $(a,x)$.
Indeed, $|X|=J(\theta)\to0$ as $\theta\to0$, and
$J(R)\omega=x-a\cos R$ at $\theta=R$. Thus $F$ depends
continuously on $a$ in $C^0(\Sn;\mathbb R^{n+1})$, which
proves the claim.

We next show that $A(a)$ is a positive multiple of $e$ for
some $a\in\Sn$. Let
$$
 a=y+\sqrt{1-|y|^2}\,e,\qquad y\in e^\perp,\quad |y|\leq1,
$$
and set
$$
 T(y)=A(a)-(A(a)\cdot e)e .
$$
On $|y|=1$, we have $a=y$ and, by \eqref{mean1},
$$
 y\cdot T(y)=a\cdot A(a)\geq\frac{2m}{3n}M>0 .
$$
If $T(y)=0$ in the closed unit ball of $e^\perp$,
then the continuous map
$y\mapsto-\frac{T(y)}{|T(y)|}$
would map the closed unit ball into itself. We apply Brouwer's
fixed point theorem to get that there would exist $y_0$ with $|y_0|=1$
such that
$$
 y_0=-\frac{T(y_0)}{|T(y_0)|}.
$$
Consequently, we have $y_0\cdot T(y_0)=-|T(y_0)|<0$, but it is a contradiction.
Thus $T(y)=0$ for some $|y|<1$. For the corresponding $a$,
we have $A(a)=\tau e$. Since $a\cdot A(a)>0$ and
$a\cdot e>0$, it follows that $\tau>0$. Taking $s={\tau\over |b|}$,
it holds
$$
 \int_\Om(F+sx)\ds=-A(a)+sb=0.
$$

It follows from \eqref{cone} that $F+sx\not\equiv0$ on $\Om$.
We apply \eqref{Rayleigh} to its components and summing up those terms, there is
\begin{equation}\label{deficit}
   \big(\mu-\mu_1(\Om)\big)\int_\Om |F+sx|^2\ds
       \geq-\Q_\Om(F+sx)>0,
\end{equation}
which means $\mu_1(\Om)<\mu$.

Finally, suppose $b=0$. Then all the coordinate functions
have mean zero on $\Om$. Applying \eqref{Rayleigh} to these
functions and summing, it holds
$$
 \mu_1(\Om)m\leq\int_\Om|\nabla x|^2\ds=nm.
$$
If equality held, each coordinate function would attain
equality in \eqref{Rayleigh} and hence satisfy the Neumann
boundary condition in the weak sense. 
We notice that the coordinate functions are smooth and $\Om$ is
Lipschitz, Green's formula implies that
$\partial_\nu x_i=0$ almost everywhere on $\partial\Om$
for $i=1,\ldots,n+1$. But from
$\nabla_{\Sn}x_i=e_i-x_ix$ and $x\cdot\nu=0$, it holds
$$
\partial_\nu x_i=(e_i-x_ix)\cdot\nu=\nu_i,
\qquad i=1,\ldots,n+1,
$$
where $\{e_1,\ldots,e_{n+1}\}$ is the standard orthonormal
basis of $\mathbb R^{n+1}$. Consequently,
$$
0=\sum_{i=1}^{n+1}|\partial_\nu x_i|^2
=|\nu|^2=1 \qquad\text{a.e. on }\partial\Om,
$$
which contradicts with the homogeneous Neumann boundary conditions.
Thus $\mu_1(\Om)<n\leq\mu$.
This completes the proof.
\end{proof}

\section{Proof of Theorem \ref{T2}}\label{sect:5}

Throughout this section, $C_{n,m_0}$ denotes a positive constant depending
only on $n$ and $m_0$, which may vary from line to line. The
difficulty in applying \eqref{deficit} directly is that $s$ may
become large when $|b|$ is small. In this case we shall use a
different family of test functions.

\begin{proof}[Proof of Theorem \ref{T2}]
 Assume that $\Om$ is not a geodesic ball and recall that
 $D=B_R(a)\setminus\Om$. We first derive a lower
 bound for $-\Q_\Om(F)$ which is independent of the choice of $a$.
 Since $2\mu-n+2\geq\mu\geq n$, it follows from \eqref{ybound} that
$$
 \int_D |W|^2\ds\leq 2\int_D\left|W+\frac{\mu}{2\mu-n+2}Y\right|^2\ds+\frac{19}{9}\norm{\nabla\psi}^2 .
 $$
 Combining this estimate with \eqref{square}, we obtain
 \begin{equation}\label{Wdeficit}
 -\Q_\Om(F)\geq\frac{4\mu m\cos R}{3n}M+\frac1{38}\int_D |W|^2\ds .
 \end{equation}
 We estimate the volume of a layer near the boundary of $B$.
 For $s\geq0$, let
 $$
 \mathcal I_s=\{\theta\in(0,R):0<\cos\theta-\cos R\leq s\}.
 $$
 Since $n\geq2$, \eqref{radialformulas} gives
 $$
   \sigma\{x\in B:\cos\theta-\cos R\leq s\}
   =\ga\int_{\mathcal I_s}\sin^{n-1}\theta\,d\theta
   \leq\ga\int_{\mathcal I_s}\sin\theta\,d\theta\leq\ga s.
 $$
 Hence
 \begin{equation}\label{Yan0-7}
   \sigma\big(D\cap\{\cos\theta-\cos R>s\}\big)
      \geq\big(\sigma(D)-\ga s\big)_+ .
\end{equation}

Multiplying (\ref{Yan0-7}) by $j s^{j-1}$ and integrating over $(0,\infty)$ yields
$$
\begin{aligned}
\int_D(\cos\theta-\cos R)^j\ds
&=\int_D\int_0^{\cos\theta-\cos R}
js^{j-1}\,ds\ds\\
&=\int_0^\infty js^{j-1}
\sigma\big(D\cap\{\cos\theta-\cos R>s\}\big)\,ds\\
&\geq\int_0^\infty js^{j-1}
\big(\sigma(D)-\ga s\big)_+\,ds\\
&=\int_0^{{\sigma(D)\over\ga}}
js^{j-1}\big(\sigma(D)-\ga s\big)\,ds\\
&=\left[\sigma(D)s^j-\frac{j\ga}{j+1}s^{j+1}
\right]_0^{{\sigma(D)\over\ga}}\\
&=\frac{\sigma(D)^{j+1}}{(j+1)\ga^j},\qquad j=1,2.
\end{aligned}
$$

On one hand, we notice
\begin{eqnarray*}
&&W=(J(\theta)-\sin\theta)\omega-(\cos\theta-\cos R)a,\\
&&a\cdot\omega=0,\quad |a|=1,\quad a\cdot W=-(\cos\theta-\cos R),
\end{eqnarray*}
by which, it follows from \(\theta<R\) on \(D\) that
$$
|W|\geq|a\cdot W|=\cos\theta-\cos R.
$$
By definition of $M$, we have
$$
\begin{aligned}
M
&=\int_{\mathbb S^n}|\cos\theta-\cos R|\,|f|\,d\sigma\\
&=\int_D(\cos\theta-\cos R)\,d\sigma
+\int_{\Omega\setminus B}(\cos R-\cos\theta)\,d\sigma\\
&\geq\int_D(\cos\theta-\cos R)\,d\sigma.
\end{aligned}
$$
On the other hand, since \(\sigma(\Omega)=\sigma(B)=m\), it holds
$$
\sigma(B\setminus\Omega)
=\sigma(\Omega\setminus B)=\sigma(D),
$$
from which, we derive
$$
\begin{aligned}
2\sigma(D)
&=\sigma(B\setminus\Omega)+\sigma(\Omega\setminus B)\\
&=\sigma(\Omega\triangle B)\\
&\geq\min_{a\in\mathbb S^n}
\sigma(\Omega\triangle B_R(a))\\
&=m\mathcal A(\Omega).
\end{aligned}
$$
Hence, we combine these estimates with the preceding layer-cake inequalities gives
$$
M\geq\frac{m^2}{8\gamma}\mathcal A(\Omega)^2,
\qquad
\int_D|W|^2\,d\sigma
\geq\frac{m^3}{24\gamma^2}\mathcal A(\Omega)^3.
$$

Furthermore, substituting these estimates into \eqref{Wdeficit} and using
$\mu\geq n$, we obtain
\begin{eqnarray}\label{Yan0-8}
 -\Q_\Om(F)
 &\geq&\frac{2\mu m\cos R}{3n\ga}\sigma(D)^2
       +\frac{\sigma(D)^3}{114\ga^2}\nonumber\\
 &\geq&\frac{m^3\cos R}{6\ga}\A(\Om)^2
       +\frac{m^3}{912\ga^2}\A(\Om)^3 .
\end{eqnarray}
Note that $m\geq m_0$. It follows from (\ref{Yan0-8}) that
\begin{equation}\label{lower}
 -\Q_\Om(F)\geq C_{n,m_0}
 \big(\cos R\,\A(\Om)^2+\A(\Om)^3\big).
\end{equation}

 Let $b=\int_\Om x\ds$ and let $\varepsilon>0$ be determined below.
 If $|b|\geq\varepsilon$, we choose $a$ and $s$ as in the proof of
 Theorem~\ref{T1}. By \eqref{Jbounds} and \eqref{X}, we have
 $|X|\leq\sin R$ on $B$ and $|X|\leq2$ on $\Sn\setminus B$.
 Moreover, since $|f|\leq1$, the elliptic estimates
 for \eqref{Poisson} yield $\|\psi\|_{C^1(\Sn)}\leq C$.
 Hence $|F|\leq C_n$ and
$$
 s=\frac{|\int_\Om F\ds|}{|b|}
 \leq\frac{C_n}{\varepsilon}.
$$
Consequently,
$$
 \int_\Om|F+sx|^2\ds\leq C_n(1+\varepsilon^{-2}).
$$
Combining \eqref{cone}, \eqref{deficit} and \eqref{lower},
we obtain
$$
 \mu-\mu_1(\Om)\geq
 \frac{C_{n,m_0}}{1+\varepsilon^{-2}}
 \big(\cos R\,\A(\Om)^2+\A(\Om)^3\big).
$$
This proves \eqref{stab} in the present case once $\varepsilon$
is fixed in terms of $n$ and $m_0$.

It remains to consider the case $|b|<\varepsilon$. Let $w$ be
the solution of
$$
   \Delta w=\chi_\Om-m\quad\text{in }\Sn,\qquad
   \int_{\Sn}w\ds=0.
$$
We subtract the mean of $x-\nabla w$ over $\Om$ and set
$$
  F_0=x-\nabla w-\frac1m\int_\Om(x-\nabla w)\ds.
$$
By the Poincar\'e inequality on $\Sn$, we have
\begin{eqnarray*}
 \norm{\nabla w}^2
 &=&-\int_{\Sn}w(\chi_\Om-m)\ds\\
 &\leq&\norm{w}\sqrt{m(1-m)}\\
 &\leq&\frac1{\sqrt n}\norm{\nabla w}\sqrt{m(1-m)}.
\end{eqnarray*}
Thus
\begin{equation}\label{wbound}
 \norm{\nabla w}^2\leq\frac{m(1-m)}n,\qquad
 \left|\int_\Om\nabla w\ds\right|
 \leq\sqrt m\norm{\nabla w}\leq\frac m{\sqrt n}.
\end{equation}
Furthermore, by use of the integrated Bochner formula, we derive
\begin{eqnarray*}
 \int_{\Sn}|d(\nabla w)|^2\ds
 &=&\int_{\Sn}\big(|\nabla^2w|^2+|\nabla w|^2\big)\ds\\
 &=&m(1-m)-(n-2)\int_{\Sn}|\nabla w|^2\ds\\
 &\leq& m(1-m),
\end{eqnarray*}
where $d(\nabla w)$ denotes the differential of $\nabla w$
viewed as an $\mathbb R^{n+1}$-valued function. Its normal
component accounts for the term $|\nabla w|^2$ in the first
equality.

Note that
$$
 x\cdot\nabla w=0,\quad \sum_{i=1}^{n+1}\nabla x_i\cdot\nabla(\nabla w)_i=\Delta w,\quad \left|\int_\Om\nabla w\ds\right|^2
 \leq m\int_\Om|\nabla w|^2\ds .
$$
By \eqref{wbound}, we derive
\begin{eqnarray*}
 \int_\Om\big(|\nabla F_0|^2-n|F_0|^2\big)\ds
 &=&-2m(1-m)+\int_\Om|d(\nabla w)|^2\ds-n\int_\Om|\nabla w|^2\ds
 +\frac nm\left|b-\int_\Om\nabla w\ds\right|^2\\
 &\leq&-m(1-m)+\frac nm|b|^2+\frac{2n}{m}|b|\left|\int_\Om\nabla w\ds\right|\\
 &\leq&-m(1-m)+\frac nm|b|^2+2\sqrt n\,|b|.
\end{eqnarray*}

We take $\varepsilon=m_0/(10\sqrt n)$ for
$m_0\leq m\leq1/2$, then it holds
$$
 \int_\Om\big(|\nabla F_0|^2-n|F_0|^2\big)\ds
 \leq-\frac m4 .
$$
On the other hand, by \eqref{wbound},
$$
 \int_\Om|F_0|^2\ds
 \leq\int_\Om|x-\nabla w|^2\ds
 =m+\int_\Om|\nabla w|^2\ds
 \leq m\left(1+\frac1n\right).
$$
Since $\int_\Om F_0\ds=0$, it follows from \eqref{Rayleigh}
that
$$
 \mu-\mu_1(\Om)\geq n-\mu_1(\Om)
 \geq\frac{n}{4(n+1)}.
$$
Finally, upon $\A(\Om)\leq2$ and $0\leq\cos R\leq1$, we obtain
$$
 \cos R\,\A(\Om)^2+\A(\Om)^3\leq12,
$$
which gives \eqref{stab}.
\end{proof}

\appendix
\section{Spherical rearrangement}\label{sect:A}

For the convenience of the reader, we give a proof of the following
special case of the spherical rearrangement inequality due to
Baernstein and Taylor \cite{BT}.

\begin{Lemma}\label{BT}
 Let $K$ be a nonnegative, nonincreasing measurable function on
$(0,\pi]$, and let $E_1$ and $E_2$ be measurable subsets of $\Sn$.
Denote by $E_1^*,E_2^*$ the geodesic balls centered at the same
 point $a\in\Sn$ such that $|E_i^*|=|E_i|$, $i=1,2$. Then
 \[
  \int_{E_1}\int_{E_2}K(d(x,y))\,d\sigma(y)d\sigma(x)
  \leq\int_{E_1^*}\int_{E_2^*}K(d(x,y))\,d\sigma(y)d\sigma(x).
 \]
\end{Lemma}
\begin{proof}
Let $H$ be a hemisphere containing $a$ in its interior and $\tau$ be the
 reflection with respect to the boundary of $H$.
 By replacing $K$ by $\min\{K,N\}$ and using the monotone convergence
 theorem, we may assume that $K$ is bounded and set $K(0)=K(0+)$.
We consider
 two nonnegative Lipschitz functions $u,v$ on $\Sn$. The polarization
 of $u$ with respect to $H$ is defined by
 $$
 u_H(x)=
 \begin{cases}
 \max\{u(x),u(\tau x)\},&x\in H,\\
 \min\{u(x),u(\tau x)\},&x\notin H.
 \end{cases}
 $$
 Clearly, $u_H$ and $u$ have the same distribution. We claim that
 \begin{equation}\label{polarization}
 \int_{\Sn}u(K*v)\ds\leq\int_{\Sn}u_H(K*v_H)\ds.
 \end{equation}
 If $x,y\in H$, then $d(x,y)\leq d(x,\tau y)$ and hence
 $K(d(x,y))\geq K(d(x,\tau y))$. 
We notice that \(\tau\) is an isometric reflection satisfying \(\tau^2=\mathrm{id}\),
and
$$
d(\tau x,\tau y)=d(x,y),\qquad d(\tau x,y)=d(x,\tau y).
$$
Grouping the integrands associated with the four pairs in
\(\{x,\tau x\}\times\{y,\tau y\}\), it holds
$$
\begin{aligned}
&K(d(x,y))u(x)v(y)
+K(d(x,\tau y))u(x)v(\tau y)+K(d(\tau x,y))u(\tau x)v(y)
+K(d(\tau x,\tau y))u(\tau x)v(\tau y)\\
&=K(d(x,y))\big(u(x)v(y)+u(\tau x)v(\tau y)\big)+K(d(x,\tau y))\big(u(x)v(\tau y)+u(\tau x)v(y)\big)\\
&=K(d(x,\tau y))
\big(u(x)+u(\tau x)\big)\big(v(y)+v(\tau y)\big)+\big(K(d(x,y))-K(d(x,\tau y))\big)
\big(u(x)v(y)+u(\tau x)v(\tau y)\big).
\end{aligned}
$$
Moreover, since \(x,y\in H\), we have
$$
d(x,y)\leq d(x,\tau y).
$$
and it follows from \(K\) is nonincreasing that
$$
K(d(x,y))-K(d(x,\tau y))\geq0.
$$
The second
 term increases or remains unchanged when the larger values of
 both functions are placed in $H$. Polarization preserves the sums
$u(x)+u(\tau x)$ and $v(y)+v(\tau y)$, while the elementary
rearrangement inequality gives
$$
 u(x)v(y)+u(\tau x)v(\tau y)
 \leq u_H(x)v_H(y)+u_H(\tau x)v_H(\tau y).
$$
Integrating over $H\times H$ and using the invariance of
$d\sigma$ under $\tau$, (\ref{polarization}) holds.

 We now consider the closure in $C(\Sn)\times C(\Sn)$ of all pairs
 obtained from $(u,v)$ by finitely many such polarizations.
 Since $u$ is Lipschitz continuous with Lipschitz constant $L$ and 
 $
 d(x,z)+d(z,y)=d(x,y),
$
we have
\begin{eqnarray*}
 |u_H(x)-u_H(y)|
 &\leq& |u_H(x)-u_H(z)|+|u_H(z)-u_H(y)|\\
 &\leq& Ld(x,z)+Ld(z,y)\\
 &=&Ld(x,y),
\end{eqnarray*}
which implies that polarization does not increase the Lipschitz constant, i.e.,
$\operatorname{Lip}(u_H)\leq\operatorname{Lip}(u)$.
Let $\mathcal F$ denote the family of all finite successive
polarizations of $u$. Since polarization preserves the uniform
norm, it holds that
$$
 \sup_{w\in\mathcal F}\|w\|_\infty\leq\|u\|_\infty,
 \qquad
 \sup_{w\in\mathcal F}\operatorname{Lip}(w)
 \leq\operatorname{Lip}(u).
$$
Hence $\mathcal F$ is uniformly bounded and equicontinuous.
By use of the Arzel\`a-Ascoli theorem, its closure
$\overline{\mathcal F}$ is compact in $C(\Sn)$ with respect
to the uniform norm. Furthermore, for any $u,v\in C(\Sn)$, it follows directly from
the definition of polarization that
\begin{eqnarray*}
 |u_H(x)-v_H(x)|
 &\leq&\max\big\{|u(x)-v(x)|,
                 |u(\tau x)-v(\tau x)|\big\}\\
 &\leq&\|u-v\|_\infty.
\end{eqnarray*}
For any $w\in\overline{\mathcal F}$, there exists a sequence
$\{w_j\}_{j=1}^\infty\subset\mathcal F$ such that
$$
 \|w_j-w\|_\infty\longrightarrow0
 \qquad\text{as }j\to\infty.
$$
which combining with $(w_j)_H\in\mathcal F$ give that
$$
 \|(w_j)_H-w_H\|_\infty
 \leq\|w_j-w\|_\infty\longrightarrow0,
$$
we conclude that $w_H\in\overline{\mathcal F}$.
Therefore, $\overline{\mathcal F}$ is stable under each
fixed polarization. 

 Let $(u_0,v_0)$ be a pair in this closure maximizing
 $\int_{\Sn}(u_0+v_0)\cos\theta\,d\sigma(x)$. If $u_0(x)<u_0(\tau x)$
 at some interior point of $H$. Polarization strictly increases the above integral due to $d(a,x)<d(a,\tau x)$ in the interior of
 $H$, but this is a contradiction. The same argument applies to $v_0$. For any
 $x,y\in\Sn$ with $d(a,x)<d(a,y)$, the reflection with normal
 $x-y$ interchanges $x$ and $y$ and places $a$ and $x$ on the same
 side. Hence $u_0(x)\geq u_0(y)$ and $v_0(x)\geq v_0(y)$. By
 continuity, both functions are constant on each geodesic sphere
 about $a$. Since uniform limits preserve the distributions in
 this closure, $u_0=u^*$ and $v_0=v^*$ are the spherical decreasing
 rearrangements of $u$ and $v$ about $a$. 
 Let $\{H_j\}$ be a sequence of hemispheres such that the
successive polarizations
$$
 u_j=(u_{j-1})_{H_j},\qquad v_j=(v_{j-1})_{H_j},\qquad u_0=u,\quad v_0=v,
$$
satisfy
$$
 u_j\to u^*,\qquad v_j\to v^*\quad\text{in }L^2(\Sn).
$$
By repeated application of \eqref{polarization}, we derive
$$
 \int_{\Sn}u(K*v)\ds\leq\int_{\Sn}u_j(K*v_j)\ds.
$$
Since $K\in L^1(\Sn)$ and polarization preserves the
$L^2$-norm, it follows from Young's inequality that
\begin{eqnarray*}
 &&\left|\int_{\Sn}u_j(K*v_j)\ds-\int_{\Sn}u^*(K*v^*)\ds\right|\nonumber\\
 &\leq&\|K\|_{L^1}
 \left(\|u_j-u^*\|_{L^2}\|v_j\|_{L^2}
 +\|u^*\|_{L^2}\|v_j-v^*\|_{L^2}\right)
 \longrightarrow0.
\end{eqnarray*}
Passing to the limit as $j\to\infty$, it holds
$$
 \int_{\Sn}u(K*v)\ds
 \leq\int_{\Sn}u^*(K*v^*)\ds.
$$

 Finally, we approximate $\chi_{E_1}$ and $\chi_{E_2}$ in
$L^1(\Sn)$ by Lipschitz functions taking values in $[0,1]$.
The spherical rearrangement is a contraction in $L^1(\Sn)$.
Indeed, since the superlevel sets of $u^*$ and $v^*$ are
concentric geodesic balls, the layer-cake representation gives
\begin{eqnarray*}
 \|u^*-v^*\|_{L^1(\Sn)}
 &=&\int_0^1\sigma\big(\{u^*>t\}\sym\{v^*>t\}\big)\,dt\\
 &=&\int_0^1\big|\sigma(\{u>t\})-\sigma(\{v>t\})\big|\,dt\\
 &\leq&\int_0^1\sigma\big(\{u>t\}\sym\{v>t\}\big)\,dt\\
 &=&\|u-v\|_{L^1(\Sn)}.
\end{eqnarray*}
Thus, if $u_j\to\chi_{E_1}$ and $v_j\to\chi_{E_2}$ in
$L^1(\Sn)$, then
$$
 u_j^*\to\chi_{E_1^*},\qquad v_j^*\to\chi_{E_2^*}\quad\text{in }L^1(\Sn).
$$
Since $K$ is bounded, the desired inequality follows by
passing to the limit in
$$
 \int_{\Sn}u_j(K*v_j)\ds
 \leq\int_{\Sn}u_j^*(K*v_j^*)\ds.
$$
\end{proof}

%\begin{spacing}{1.2}
%\noindent\textbf{Declaration of competing interest}. 
	
%The authors declare no conflicts of interest.\\

%\noindent\textbf{Acknowledgements}
	
%This work is partially supported by NSFC. No 12671189.\\ 
	
%\noindent\textbf{Data availability}
	
%Data sharing not applicable to this article as no data sets were generated or analyzed during the currentstudy.
%\end{spacing}

\end{document}